\documentclass[nonatbib]{elsarticle}

\usepackage{amsmath,amsthm,amsfonts,amssymb,amscd, mathrsfs}
\usepackage{mathtools}
\usepackage{xspace}
\usepackage{graphicx}
\usepackage{xcolor}
\usepackage{subcaption}
\usepackage{mwe}
\usepackage[hidelinks]{hyperref}
\usepackage{booktabs}
\usepackage{array}
\usepackage{siunitx}
\usepackage{thmtools}
\usepackage{cleveref}
\usepackage{todonotes}
\usepackage{tikz-cd}
\usepackage{pgfplots}
\pgfplotsset{compat=1.18}
\usepackage[giveninits=true]{biblatex}
\usepgfplotslibrary{fillbetween}

\newtheorem{thm}{Theorem}[section]

\newtheorem{lem}[thm]{Lemma}
\newtheorem{prop}[thm]{Proposition}

\theoremstyle{definition}
\newtheorem{defn}[thm]{Definition}
\theoremstyle{remark}
\newtheorem{rem}[thm]{Remark}
\newtheorem{assum}[thm]{Assumption}
\crefname{assum}{assumption}{assumptions}
\Crefname{assum}{Assumption}{Assumptions}
\crefname{lem}{lemma}{lemmas}
\Crefname{lem}{Lemma}{Lemmas}
\crefname{prop}{proposition}{propositions}
\Crefname{prop}{Proposition}{Propositions}

\newcommand{\wlg}{w.l.o.g.\@\xspace}

\newcommand{\NN}{\mathbb{N}}
\newcommand{\RR}{\mathbb{R}}

\DeclareMathOperator{\Img}{im}
\DeclareMathOperator{\Ker}{ker}
\newcommand{\image}[1]{\Img\left(#1\right)}
\newcommand{\kernel}[1]{\Ker\left(#1\right)}

\newcommand{\assumptionbox}[2]{%
  \begin{tikzpicture}
    \node[rectangle, draw=black, fill=gray!30, thick, inner sep=5pt] {
      \begin{minipage}{0.9\textwidth}
        \begin{assum}#2
          #1
        \end{assum}
      \end{minipage}
    };
  \end{tikzpicture}%
}

\newcommand{\manidim}{n}
\newcommand{\domain}{\Omega}

\newcommand{\level}{\ell}

\newcommand{\bspan}[1]{\basisspan\left(#1\right)}

\newcommand{\knotsymb}{\xi}
\newcommand{\Knotsymb}{\bv{\Xi}}
\newcommand{\knotvec}[1]{\Knotsymb_{#1}}
\newcommand{\knot}[1]{\knotsymb_{#1}}
\newcommand{\brksymb}{\zeta}
\newcommand{\brk}[1]{\brksymb_{#1}}
\newcommand{\polysymb}{p}
\newcommand{\poly}[1]{\polysymb_{#1}}
\newcommand{\bsp}{B}
\newcommand{\sbsp}{\beta}
\newcommand{\hb}{H}

\newcommand{\funcspace}[1]{\mathbb{#1}}
\newcommand{\form}[1]{\mathscr{#1}}
\newcommand{\basis}[1]{\mathcal{#1}}
\newcommand{\bspbasis}{\basis{\bsp}}
\newcommand{\hbbasis}{\basis{\hb}}

\newcommand{\bspspace}{\funcspace{\bsp}}
\newcommand{\bspform}{\form{\bsp}}
\newcommand{\hbspace}{\funcspace{\hb}}

\newcommand{\hbform}{\form{\hb}}

\newcommand{\meshsymb}{Q}
\newcommand{\meshel}{{\meshsymb}}
\newcommand{\mesh}{\mathcal{\meshsymb}}

\newcommand{\bv}[1]{\boldsymbol{\mathrm{#1}}}
\newcommand{\abs}[1]{\lvert #1 \rvert}

\DeclareMathOperator{\support}{supp}
\newcommand{\supp}[1]{\support\left(#1\right)}
\newcommand{\csupp}[1]{\overline{\support\left(#1\right)}}

\DeclareMathOperator{\rank}{rank}
\DeclareMathOperator{\grad}{\bv{grad}}
\DeclareMathOperator{\rot}{\nabla\times}

\DeclareMathOperator{\sskw}{sskw}
\DeclareMathOperator{\mskw}{mskw}

\DeclareMathOperator{\basisspan}{span}

\newcommand{\hide}[1]{\iffalse #1 \fi}
\newcommand{\logLogSlopeTriangle}[5]
{

  \pgfplotsextra
  {
    \pgfkeysgetvalue{/pgfplots/xmin}{\xmin}
    \pgfkeysgetvalue{/pgfplots/xmax}{\xmax}
    \pgfkeysgetvalue{/pgfplots/ymin}{\ymin}
    \pgfkeysgetvalue{/pgfplots/ymax}{\ymax}

    \pgfmathsetmacro{\xArel}{#1}
    \pgfmathsetmacro{\yArel}{#3}
    \pgfmathsetmacro{\xBrel}{#1-#2}
    \pgfmathsetmacro{\yBrel}{\yArel}
    \pgfmathsetmacro{\xCrel}{\xArel}

    \pgfmathsetmacro{\lnxB}{\xmin*(1-(#1-#2))+\xmax*(#1-#2)}%
    \pgfmathsetmacro{\lnxA}{\xmin*(1-#1)+\xmax*#1}%
    \pgfmathsetmacro{\lnyA}{\ymin*(1-#3)+\ymax*#3}%
    \pgfmathsetmacro{\lnyC}{\lnyA+#4*(\lnxA-\lnxB)}
  \pgfmathsetmacro{\yCrel}{\lnyC-\ymin)/(\ymax-\ymin)}%

  \coordinate (A) at (rel axis cs:\xArel,\yArel);
  \coordinate (B) at (rel axis cs:\xBrel,\yBrel);
  \coordinate (C) at (rel axis cs:\xCrel,\yCrel);

  \draw[#5]   (A)-- node[pos=0.5,anchor=north] {1}
  (B)--
  (C)-- node[pos=0.5,anchor=west] {#4}
  cycle;
}
}

\newcommand{\Bll}[1]{\bspbasis^{#1}_{\level, \level+1}}

\newcommand{\cohomo}{\mathfrak{H}}

\newcommand{\elasticitycomplex}[1]{
  \begin{tikzcd}[ampersand replacement=\&]
    #1^{\bv{p}-(0,0)} \arrow[r, "\nabla \nabla"] \&
    \bv{\Sigma} \arrow[r, "\rot"] \&
    \begin{pmatrix}
      #1^{\bv{p}-(2,1)} \\
      #1^{\bv{p}-(1,2)}
    \end{pmatrix}
  \end{tikzcd}
}
\newcommand{\rotelasticitycomplex}[1]{
  \begin{tikzcd}[ampersand replacement=\&]
    #1^{\bv{p}} \arrow[r, "\nabla \times \nabla \times"] \&
    \funcspace{W} \arrow[r, "\nabla \cdot"] \&
    \funcspace{V}
  \end{tikzcd}
}

\newcommand{\formbgg}[1]{
  \def\vdotgap{-4.0ex}
  \begin{tikzcd}[ampersand replacement=\&]
    \krformspace{H^{q}}{0,0} \arrow[r, "D^{0,0}"] \&
    \krformspace{H^{q-1}}{1,0} \arrow[r, "D^{1,0}"] \&
    \dots \arrow[r, "D^{\manidim-1,0}"] \&
    \krformspace{H^{q-n}}{\manidim,0} \\
    \krformspace{H^{q-1}}{0,1} \arrow[r, "D^{0,1}"]
    \arrow[ru, "S^{0,1}"]\&
    \krformspace{H^{q-2}}{1,1} \arrow[r, "D^{1,1}"]\arrow[ru, "S^{1,1}"] \&
    \dots \arrow[r, "D^{\manidim-1,1}"]\arrow[ru, "S^{\manidim-1,1}"] \&
    \krformspace{H^{q-n-1}}{\manidim,1} \\[\vdotgap]
    \vdots \& \vdots \& \& \vdots \&\\[\vdotgap]
    \krformspace{H^{q-n+1}}{0,n-1} \arrow[r, "D^{0,n-1}"] \&
    \krformspace{H^{q-n}}{1,n-1} \arrow[r, "D^{1,n-1}"] \&
    \dots \arrow[r, "D^{\manidim-1,n-1}"] \&
    \krformspace{H^{q-2n+1}}{\manidim,n-1} \\
    \krformspace{H^{q-n}}{0,n} \arrow[r, "D^{0,n}"]
    \arrow[ru, "S^{0,n}"]\&
    \krformspace{H^{q-n-1}}{1,n} \arrow[r, "D^{1,n}"]\arrow[ru, "S^{1,n}"]
    \&
    \dots \arrow[r, "D^{\manidim-1,n}"]\arrow[ru, "S^{\manidim-1,n}"] \&
    \krformspace{H^{q-2n}}{\manidim,n}
    \mathrlap{#1}
  \end{tikzcd}
}

\newcommand{\formbggrows}[1]{
  \begin{tikzcd}[ampersand replacement=\&]
    \krformspace{H^{q}}{0,r} \arrow[r, "D^{0,r}"] \&
    \krformspace{H^{q-1}}{1,r} \arrow[r, "D^{1,r}"] \&
    \dots \arrow[r, "D^{\manidim-1,r}"] \&
    \krformspace{H^{q-n}}{\manidim,r} \\
    \krformspace{H^{q-1}}{0,r+1} \arrow[r, "D^{0,r+1}"]
    \arrow[ru, "S^{0,r+1}"]\&
    \krformspace{H^{q-2}}{1,r+1} \arrow[r, "D^{1,r+1}"]\arrow[ru, "S^{1,r+1}"] \&
    \dots \arrow[r, "\quad D^{\manidim-1,r+1}"]\arrow[ru, "S^{\manidim-1,r+1}"] \&
    \krformspace{H^{q-n-1}}{\manidim,r+1}
    \mathrlap{#1}
  \end{tikzcd}
}

\newcommand{\discretebgg}[2]{
  \def\vdotgap{-4.0ex}
  \begin{tikzcd}[ampersand replacement=\&]
    \krformspace{#1}{0,0} \arrow[r, "D^{0,0}"] \&
    \krformspace{#1}{1,0} \arrow[r, "D^{1,0}"] \&
    \dots \arrow[r, "D^{\manidim-1,0}"] \&
    \krformspace{#1}{\manidim,0} \\
    \krformspace{#1}{0,1} \arrow[r, "D^{0,1}"]
    \arrow[ru, "S^{0,1}"]\&
    \krformspace{#1}{1,1} \arrow[r, "D^{1,1}"]\arrow[ru, "S^{1,1}"] \&
    \dots \arrow[r, "D^{\manidim-1,1}"]\arrow[ru, "S^{\manidim-1,1}"] \&
    \krformspace{#1}{\manidim,1} \\[\vdotgap]
    \vdots \& \vdots \& \& \vdots \&\\[\vdotgap]
    \krformspace{#1}{0,n-1} \arrow[r, "D^{0,n-1}"] \&
    \krformspace{#1}{1,n-1} \arrow[r, "D^{1,n-1}"] \&
    \dots \arrow[r, "D^{\manidim-1,n-1}"] \&
    \krformspace{#1}{\manidim,n-1} \\
    \krformspace{#1}{0,n} \arrow[r, "D^{0,n}"]
    \arrow[ru, "S^{0,n}"]\&
    \krformspace{#1}{1,n} \arrow[r, "D^{1,n}"]\arrow[ru, "S^{1,n}"]
    \& \dots \arrow[r, "D^{\manidim-1,n}"]\arrow[ru, "S^{\manidim-1,n}"] \&
    \krformspace{#1}{\manidim,n}
    \mathrlap{#2}
  \end{tikzcd}
}

\newcommand{\discretebggrows}[2]{
  \begin{tikzcd}[ampersand replacement=\&]
    \krformspace{#1}{0,r} \arrow[r, "D^{0,r}"] \&
    \krformspace{#1}{1,r} \arrow[r, "D^{1,r}"] \&
    \dots \arrow[r, "D^{\manidim-1,r}"] \&
    \krformspace{#1}{\manidim,r} \\
    \krformspace{#1}{0,r+1} \arrow[r, "D^{0,r+1}"]
    \arrow[ru, "S^{0,r+1}"]\&
    \krformspace{#1}{1,r+1} \arrow[r, "D^{1,r+1}"]\arrow[ru, "S^{1,r+1}"] \&
    \dots \arrow[r, "\quad D^{\manidim-1,r+1}"]\arrow[ru, "S^{\manidim-1,r+1}"] \&
    \krformspace{#1}{\manidim,r+1}
    \mathrlap{#2}
  \end{tikzcd}
}

\newcommand{\hbbgg}[2]{
  \discretebgg{\hbform^{#1}}{#2}
}

\newcommand{\hbbggrows}[2]{
  \discretebggrows{\hbform^{#1}}{#2}
}

\newcommand{\twodbgg}[2]{
  \begin{tikzcd}[ampersand replacement=\&]
    #1^{\bv{p} - (0,0)} \arrow[r, "\nabla"] \&
    \begin{pmatrix}
      #1^{\bv{p}-(1,0)} \\
      #1^{\bv{p}-(0,1)}
    \end{pmatrix}
    \arrow[r, "\rot"] \&
    #1^{\bv{p}-(1,1)} \\
    \begin{pmatrix}
      #1^{\bv{p}-(1,0)} \\
      #1^{\bv{p}-(0,1)}
    \end{pmatrix} \arrow[r, "\nabla"] \arrow[ru, "I"] \&
    \begin{pmatrix}
      #1^{\bv{p}-(2,0)} &  #1^{\bv{p}-(1,1)} \\
      #1^{\bv{p}-(1,1)} &  #1^{\bv{p}-(0,2)}
    \end{pmatrix} \arrow[r, "\rot"]\arrow[ru, "-2\sskw"] \&
    \begin{pmatrix}
      #1^{\bv{p}-(2,1)} \\
      #1^{\bv{p}-(1,2)}
    \end{pmatrix} \\
    #1^{\bv{p}-(1,1)} \arrow[r, "\nabla"] \arrow[ru, "\mskw"]\&
    \begin{pmatrix}
      #1^{\bv{p}-(2,1)} \\
      #1^{\bv{p}-(1,2)}
    \end{pmatrix} \arrow[r, "\rot"]\arrow[ru, "I"] \&
    #1^{\bv{p} - (2,2)} \mathrlap{#2}
  \end{tikzcd}
}

\newcommand{\twodhbbgg}[1]{
  \twodbgg{\hbspace}{#1}
}

\newcommand{\qbox}[1]{\(#1\)-box}
\newcommand{\qmesh}[1]{\(#1\)-mesh}

\DeclareMathOperator{\alt}{Alt}
\newcommand{\altform}[2][\RR^{\manidim}]{\alt^{#2}#1}
\newcommand{\tanspace}{T_{x}\domain}
\newcommand{\formspacesymb}{\Lambda}
\newcommand{\formspace}[2][\left(\domain\right)]{\formspacesymb^{#2}#1}
\newcommand{\krformspace}[3][]{#2\formspace[#1]{#3}}

\def\ps@pprintTitle{%
  \let\@oddhead\@empty
  \let\@evenhead\@empty
  \def\@oddfoot{}%
\let\@evenfoot\@oddfoot}
\makeatother

\begin{document}
\begin{frontmatter}
  \title{
  Locally Refinable Discrete BGG Spline Complexes
}

\author[delft]{Diogo C. Cabanas}
\ead{d.costacabanas@tudelft.nl}
\author[delft]{Deepesh Toshniwal}
\ead{d.toshniwal@tudelft.nl}

\address[delft]{
  Delft Institute of Applied Mathematics, Delft University of Technology, The Netherlands
}

  \begin{abstract}
  Finite element exterior calculus provides a powerful framework for structure-preserving
  discretizations of partial differential equations through the study of Hilbert complexes.
  While isogeometric discretizations of the de Rham complex are well established, extending
  these techniques to locally refined spline spaces on more general complexes remains an
  open challenge.
  In particular, hierarchical B-splines (HB-splines) generally fail to preserve the
  cohomology of continuous Hilbert complexes under arbitrary local refinement,
  requiring
  suitable refinement strategies to maintain the underlying mathematical structure.

  In this work, we prove that an a priori \qbox{(\bv{p}+\bv{1})} refinement strategy using
  HB-spline spaces leads to the expected cohomology of Bernstein--Gelfand--Gelfand (BGG)
  complexes.
  The proof proceeds by establishing the expected cohomology of every input complex
  required by
  the BGG construction, and showing that the associated linking maps satisfy the
  necessary algebraic
  conditions.
  Numerical examples demonstrate the absence of spurious cohomology, the correctness of the
  resulting discretizations, and the effectiveness of the proposed refinement strategy.
\end{abstract}

\end{frontmatter}

\section{Introduction}\label{sec:introduction}

The study and development of accurate, stable, and efficient numerical methods to
approximate the solution of partial differential equations (PDEs) has a long-standing
history \cite{Courant1928}. In recent years, finite element exterior calculus (FEEC)
\cite{Arnold2006, Arnold2010} has shed new light on how to construct such methods, by
analyzing the structure of Hilbert complexes. In particular, finite element spaces should
fit into a commuting diagram for the complex in question. By doing so, these spaces
preserve, at the discrete level, fundamental geometric and topological invariants of the
continuous solution, such as divergence constraints in electromagnetism or angular momentum
in elasticity. A prototypical example is the de Rham complex, with applications in
electromagnetism \cite{Doelz2024}, fluid dynamics \cite{Evans2013}, fluid-structure
interaction \cite{Kamensky2017}, magnetohydrodynamics \cite{Holderied2021}, and plasma
physics \cite{CamposPinto2022}. The FEEC framework for de Rham complexes has been applied to
isogeometric analysis, and is especially well understood in tensor-product settings
\cite{Buffa2010, Buffa2011}.

Even though the tensor-product construction mentioned before is accurate and stable, it is
not necessarily efficient. It is often the case in industrial applications that detailed
geometric features, or solution singularities, are localized to small regions of the
physical domain. Such problems therefore require local refinement strategies to be
computationally feasible, whereas every refinement is inherently global in a tensor-product
setting. To avoid this shortcoming, several locally refinable spline spaces have been
studied, for instance T-splines \cite{Sederberg2003, Sederberg2004}, LR-splines
\cite{Dokken2013, Johannessen2014}, and most notably hierarchical B-splines (HB-splines)
\cite{Forsey1988, Vuong2011} and their truncated counterparts, truncated hierarchical
B-splines (THB-splines) \cite{Giannelli2012, Giannelli2013}.

The present work focuses on the latter two spline types, due to the simplicity of their
construction. However, despite their simple nature, it has been shown that arbitrary local
refinements of HB-spline spaces may alter the cohomology, and destroy exactness, of the
discrete de Rham complex \cite{Evans2018}. Some restrictions on the local refinement are
needed to ensure cohomology preservation of the complex, with sufficient conditions for the
two-dimensional case given in \cite{Evans2018} and for general dimensions in
\cite{Shepherd2024}. In adaptive refinement schemes, the configuration of the
locally refined mesh is not always known beforehand, so the conditions for
structure-preservation are not guaranteed. Two approaches have been proposed to solve this
issue: the first ensures the desired conditions of the refined spaces, in two dimensions, by
modifying the mesh at each step of an adaptive loop \cite{C.Cabanas2026-2}; the
second restricts
a priori the allowed refinement to guarantee the preservation conditions at each step, for
general dimensions \cite{Dijkstra2026}. The two alternatives have opposing advantages and
disadvantages, with the first allowing for more general refinements at the cost of being
more computationally expensive, and vice versa.
In this work we adopt the second option, since it yields a refinement strategy that is
simple to implement and naturally extends to arbitrary dimensions.

While the de Rham complex is an essential part of FEEC, as it allows for a structured
understanding, study, and discretization of a broad class of PDEs, some physical problems
fall outside its scope. Examples include the elasticity (Kröner) complex with applications
in continuum mechanics \cite{Arnold2002, Arnold2007}, and the Hessian and div div complexes,
with applications in general relativity \cite{Hu2022}, and biharmonic and plate problems
\cite{Pauly2018}. To derive these complexes systematically from simpler ones, such as the de
Rham complex, a construction has been developed \cite{Arnold2021} based on the
Bernstein--Gelfand--Gelfand (BGG) resolution of finite-dimensional irreducible
representations of semi-simple Lie algebras, and the associated BGG sequences
\cite{Cap2001}. In short, the construction defines new complexes by linking together two
input complexes satisfying some given conditions. Several properties of the resulting
output complex can then be derived from the two input complexes, such as the
dimensions of the output cohomology spaces.
Analogously to the de Rham complex, isogeometric analysis has been successfully applied to
BGG complexes in a tensor-product setting \cite{Bonizzoni2024}, but the work for
locally refined splines is still lacking. Unlike the de Rham complex, BGG complexes couple
multiple exact sequences through algebraic linking maps, making preservation under local
refinement considerably more delicate.

The main theoretical result of the paper is \cref{thm:exact-bgg}, showing that an a priori
refinement scheme can guarantee cohomology preservation of BGG complexes with HB-splines.
Concretely, we extend the results of \cite{Dijkstra2026}, and show that the
\qbox{(\bv{p}+\bv{1})} refinement strategy ensures preservation of the BGG complex
cohomology. The proofs consist of leveraging the construction in \cite{Arnold2021}, by
showing that the preservation conditions in \cite{Shepherd2024} are satisfied for all input
complexes, at each refinement level. These results imply the cohomological preservation of
HB-spline BGG complexes.

In summary, the paper is structured as follows:
In \cref{sec:bgg} we present the necessary concepts and notation required to define BGG
diagrams and complexes.
Next, in \cref{sec:splines} we recall some definitions and properties of B-splines, their
tensor products, and the hierarchical algorithm; we conclude the section by introducing the
HB-spline BGG diagram, followed by an example output complex.
In \cref{sec:hierarchical-bgg} we prove the most significant results of the paper, regarding
the cohomology of BGG complexes.
Finally, \cref{sec:numerics} presents numerical experiments that illustrate the importance
of cohomology preservation, validate the proposed discretizations, and demonstrate the
effectiveness of the refinement strategy.

\section{BGG Complexes}
\label{sec:bgg}

In this section, we provide a brief self-contained introduction to the concepts and notation
required to define BGG diagrams, and then derive their output complexes. A more complete
description can be found in \cite{Arnold2021}. We start by setting some exterior algebra
notation in \cref{subsec:bgg-algebra}, and then do the same for exterior calculus in
\cref{subsec:bgg-calculus}. The construction of BGG diagrams and complexes is presented in
\cref{subsec:bgg-diagram,subsec:bgg-complexes}, respectively.

\subsection{Exterior Algebra}\label{subsec:bgg-algebra}

For \(j \geq 0\), we will use the standard notation \(\altform{j}\) to denote algebraic
\(j\)-forms: the vector space of alternating \(j\)-linear maps \((\RR^n)^j \to \RR\).
Elements of \(\altform{j}\) may be equivalently viewed as \(j\)-covectors acting on
\(j\)-vectors.
Also, we define \(\altform{j, r}\coloneqq \altform{j} \otimes \altform{r}\) as the set of
\((j+r)\)-linear maps over \(\RR^{\manidim}\) that are independently skew-symmetric in the
first \(j\) and the last \(r\) variables, respectively.
These spaces arise naturally in the BGG construction of \cref{subsec:bgg-diagram}, where
differential forms are coupled through tensor-product structures.

We define the algebraic operator \(s^{j,r}:\altform{j,r} \to \altform{j+1, r-1}\) such that,
for \(\omega \otimes \mu \in \altform{j,r}\), the following holds for all \(v_{1},\dots,
v_{j+r} \in \RR^{\manidim}\),
\begin{equation}\label{eq:sjr-def}
  \begin{split}
    &s^{j,r}(\omega\otimes \mu)\left(v_{1},\dots,v_{j+r}\right)
    \coloneqq\\
    &\qquad\sum_{l=1}^{j+1}(-1)^{l+1}\omega\left(v_{1},\dots,\hat{v_{l}},\dots,v_{j+1}\right)
    \mu\left(v_{l},v_{j+2},\dots,v_{j+r}\right)\;,
  \end{split}
\end{equation}
where \(\hat{v_{l}}\) denotes a suppressed entry, and \(s^{j,r}\) is extended to all of
\(\altform{j,r}\) by linearity.
An equivalent coordinate representation of \(s^{j,r}\) can be written in terms of a basis
for algebraic forms. Let \(\bv{\sigma} \in \Sigma(j,\manidim)\) and \(\bv{\tau} \in
\Sigma(r,\manidim)\) be increasing multi-indices of \(j\) and \(r\) elements of
\(\{1,\dots,\manidim\}\), respectively.
Then
\begin{align}\label{eq:sjr-coord}
  &s^{j, r} \left(\left(dx^{\sigma_{1}}\wedge \dots \wedge
    dx^{\sigma_{j}}\right)\otimes\left(dx^{\tau_{1}}\wedge \dots \wedge
  dx^{\tau_{r}}\right)\right) = \\
  &\sum_{l=1}^{r}(-1)^{l+1}
  \left(dx^{\tau_l}\wedge dx^{\sigma_{1}}\wedge \dots \wedge dx^{\sigma_{j}}\right) \otimes
  \left(dx^{\tau_{1}}\wedge \dots\wedge \widehat{dx^{\tau_{l}}}\wedge \dots
  \wedge dx^{\tau_{r}}\right).
\end{align}
These operators will be necessary in \cref{subsec:bgg-diagram} to define BGG diagrams.
In fact, given that our construction of discrete function spaces will rely heavily on a
tensor-product structure, we introduce some of the necessary notation here.

Consider a sequence of algebraic forms \((\omega_{k})_{k}\) such that
\(\omega_{k}=a_k (dx^k)^{j_k}\in \altform[\RR]{j_k},\, j_k \in \{0,1\},\,
k=1,\dots,\manidim\).
Given \(j=\sum_{k}j_k\), we define \(\omega \in \altform{j}\) as
\[
  \begin{split}
    \omega = \omega_{1} \wedge \cdots \wedge \omega_{\manidim} &=
    a_{1}\left(dx^{1}\right)^{j_1}\wedge \cdots \wedge
    a_{\manidim}\left(dx^{\manidim}\right)^{j_\manidim}\\
    &\coloneqq
    \left(\prod_{k=1}^{\manidim}a_k\right)\left(dx^{1}\right)^{j_1}\wedge \cdots \wedge
    \left(dx^{\manidim}\right)^{j_\manidim},
  \end{split}
\]
where
\[
  (dx^{k})^{j_k} \coloneqq
  \begin{cases*}
    dx^{k}, & \( j_k = 1 \), \\
    1, & \( j_k = 0 \).
  \end{cases*}
\]

As the previous notation can become too cumbersome for manipulation, several auxiliary
definitions are made for compactness.
We define the characteristic vector \(\bv{j}=\bv{j}(\bv{\sigma})\) of \(\bv{\sigma}
\in \Sigma(j, \manidim)\) by
\[
  j_k \coloneqq
  \begin{cases*}
    1, & \( k \in \bv{\sigma}\), \\
    0, & \( k \not\in \bv{\sigma}\).
  \end{cases*}
\]
Then, given \(j \in \{0,\dots,n\}\), we write
\[
  X_j \coloneqq \left\{ \bv{j}(\bv{\sigma}): \bv{\sigma} \in \Sigma(j, n)\right\}.
\]
Note that it is possible to write a basis for \(\altform{j}\) in two ways, using either side
of the equality
\[
  dx^{\bv{\sigma}} \coloneqq dx^{\sigma_1}\wedge \cdots\wedge dx^{\sigma_{j}} =
  (dx^{1})^{j_1} \wedge \cdots \wedge (dx^{\manidim})^{j_\manidim}.
\]

The following result shows that \(s^{j,r}\) is a graded map on $\altform{j,r}$, and this
observation will be used in
\cref{sec:splines,sec:hierarchical-bgg} to show that it preserves the piecewise-polynomial
structure of splines.
\begin{lem}[Grading]\label{lem:grading}
  For \(\bv{\sigma} \in \Sigma(j,\manidim)\) and \(\bv{\tau} \in
  \Sigma(r,\manidim)\), let
  \[
    \bv{m}(\bv{\sigma}, \bv{\tau}) \coloneqq \bv{j}(\bv{\sigma}) + \bv{r}(\bv{\tau})
    \in \{0,1,2\}^{\manidim},
  \]
  and let \(\altform[]{j,r}_{\bv{m}}\) denote the span of those basis elements
  \(dx^{\bv{\sigma}} \otimes dx^{\bv{\tau}}\) with \(\bv{m}(\bv{\sigma},\bv{\tau}) =
  \bv{m}\).
  Then
  \[
    \altform[]{j,r} = \bigoplus_{\bv{m}} \altform[]{j,r}_{\bv{m}}, \qquad
    s^{j,r}\left(\altform[]{j,r}_{\bv{m}}\right) \subseteq
    \altform[]{j+1,r-1}_{\bv{m}},
  \]
  so that \(s^{j,r} = \bigoplus_{\bv{m}} s^{j,r}_{\bv{m}}\), where \(s^{j,r}_{\bv{m}}\)
  denotes the restriction of \(s^{j,r}\) to \(\altform[]{j,r}_{\bv{m}}\).
\end{lem}
\begin{proof}
  The first identity is immediate. For the second, note from \eqref{eq:sjr-coord} that
  \(s^{j,r}\) maps \(dx^{\bv{\sigma}} \otimes dx^{\bv{\tau}}\) to a linear combination of
  terms in which exactly one index, say \(k\), is moved from the second tensor factor to
  the first. Such a move increases \(\bv{j}\) by \(\bv{\delta}_{k}\) and decreases
  \(\bv{r}\) by the same \(\bv{\delta}_{k}\), where \(\bv{\delta}_{k}\) denotes the
  \(k\)-th unit vector.
  This leaves \(\bv{m}\) unchanged, and the claim follows by linearity.
\end{proof}

\subsection{Exterior Calculus}
\label{subsec:bgg-calculus}

As we are interested in discretizing the PDEs associated with a continuous problem, we now
transition from exterior algebra to exterior calculus.
The basic idea is to assign an algebraic \(j\)-form to the tangent space at each point of a
manifold, thus defining a \(j\)-covector field.
We note that the BGG construction of \cref{subsec:bgg-diagram} is only valid for the flat
metric and connection on Lipschitz domains in \(\RR^n\), and extending it beyond the flat
setting requires nontrivial additional curvature terms \cite{Cap2025}.
In this work, we restrict our attention to \(n\)-dimensional unit hypercubes \(\domain
\subset \RR^\manidim\), possibly up to an affine transformation.

A differential \(j\)-form \(\omega\) on \(\domain\) is a map satisfying \(\omega_{x} \in
\altform[\RR^\manidim]{j}\), for \(x \in \domain\).
Equivalently,
\[
  \omega_{x}(v_1,\dots,v_{j}) \in \RR,\quad
  \forall x\in \domain, v_1,\dots,v_j \in \RR^\manidim,
\]
where we identify \(\tanspace \cong \RR^\manidim\).
The space of all differential \(j\)-forms over \(\domain\) will be denoted as
\(\formspace{j}\).

An object of special interest in exterior calculus, and one of its most powerful tools, is
the exterior derivative.
This is a differential operator that maps \(\formspace{j}\) to \(\formspace{j+1}\).
We will introduce it in full generality first, and immediately after apply the definition to
a simpler example to recover an operator from vector calculus.

The exterior derivative \(d^{j}:\formspace{j} \to \formspace{j+1}\) is defined as
\begin{equation}
  (d^{j}\omega)_{x}(v_1,\dots,v_{j+1}) =
  \sum_{i=1}^{j+1} (-1)^{i+1} \partial_{v_{i}} \omega_{x}(
    v_{1},\dots,\widehat{v_{i}},\dots,v_{j+1}
  ),
  \label{eq:exterior-derivative}
\end{equation}
where \(\partial_{v_{i}}\) is the directional derivative along \(v_{i}\).
As an example, if we consider \(\omega \in \formspace{0}\), meaning \(\omega\) is a scalar
function, then
\[
  d^{0}\omega = \sum^{\manidim}_{k=1} \frac{\partial \omega}{\partial x^{k}} dx^{k} =
  \grad(\omega) \cdot (dx^{1},\dots,dx^{\manidim}).
\]

Similarly to what happens for algebraic \(j\)-forms, one can write a basis for differential
\(j\)-forms.
Given real-valued functions \(\alpha_{\bv{\sigma}}:\domain \to \RR\), we define \(\omega \in
\formspace{j}\) by
\[
  \omega_{x} \coloneqq \sum_{\bv{\sigma} \in \Sigma(j,\manidim)} \alpha_{\bv{\sigma}}(x)
  dx^{\sigma_1} \wedge \dots \wedge dx^{\sigma_j} = \sum_{\bv{\sigma} \in
  \Sigma(j,\manidim)} \alpha_{\bv{\sigma}}(x) dx^{\bv{\sigma}}.
\]
To help clarify the smoothness of the differential form, we specify the function space to
which every \(\alpha_{\bv{\sigma}}\) belongs, and prepend that to \(\formspace{j}\).
For example, if \(H^q\) is a Sobolev space of order \(q\) and all \(\alpha_{\bv{\sigma}} \in
H^q\), then we say that \(\omega \in H^q\formspace{j}\).
To ease the notational load, we will from now on omit the explicit mention of the domain
\(\domain\), as it is usually clear from context, and simply write \(H^q\formspace[]{j}\).

The exterior derivative induces a sequence of Sobolev differential forms, yielding what is
called a Hilbert complex.
A prototypical example is the de Rham complex. One version of this complex, for some
\(q\in\RR\), can be written as
\begin{equation}
  H^{q}\formspace[]{0}
  \xrightarrow{d^0}H^{q-1}\formspace[]{1} \xrightarrow{d^1}
  \cdots \xrightarrow{d^{n-1}} H^{q-n}\formspace[]{n}\;.
  \label{eq:de-rham-complex}
\end{equation}
By definition, a complex satisfies \(\image{d^{k-1}} \subseteq \kernel{d^{k}}\), where
\(\Img\) and \(\Ker\) denote the image and kernel. This means one may define a set of
equivalence classes, called cohomology groups. They are defined as
\[
  \cohomo^{k} \coloneqq \kernel{d^{k}} / \image{d^{k-1}}.
\]
When unclear from context, we append the complex to disambiguate between complexes,
writing, for instance, \(\cohomo^{k}(H^{q-\bullet}\formspace[]{\bullet})\).

\subsection{BGG Diagrams}\label{subsec:bgg-diagram}

Before introducing the BGG diagram, we extend the notation of \cref{subsec:bgg-algebra} to
Hilbert complexes.
To start, recall that given \(\omega \in H^{q}\formspace[]{j}\), and \(x \in \domain\), we
have
\[
  \altform[\RR^\manidim]{j} \ni \omega_{x} = \sum_{\bv{\sigma} \in \Sigma(j,\manidim)}
  \alpha_{\bv{\sigma}}(x) dx^{\bv{\sigma}},
\]
where \(\alpha_{\bv{\sigma}} \in H^q\).
Hence, we identify \(H^{q}\formspace[]{j}\) with
\[
  H^{q}\otimes\altform{j} \coloneqq \left\{ \sum_{\bv{\sigma} \in
    \Sigma(j,\manidim)}\alpha_{\bv{\sigma}} \otimes dx^{\bv{\sigma}}: \alpha_{\bv{\sigma}}
    \in H^q
  \right\}.
\]
Consequently, it is natural to define \(H^{q}\formspace[]{j, r}\) as
\begin{equation}\label{eq:hq-def}
  H^{q}\formspace[]{j, r}\coloneqq \left\{
    \sum_{\substack{\bv{\sigma} \in \Sigma(j,\manidim), \\ \bv{\tau} \in
    \Sigma(r,\manidim)}}\alpha_{\bv{\sigma},\bv{\tau}} \otimes dx^{\bv{\sigma}} \otimes
    dx^{\bv{\tau}}: \alpha_{\bv{\sigma},\bv{\tau}} \in H^q
  \right\}.
\end{equation}
Accordingly, we define \(
  S^{j,r}:\krformspace{H^{q}}{j,r} \to \krformspace{H^{q}}{j+1,r-1}
\) by
\begin{equation}\label{eq:S-map}
  S^{j,r} \coloneqq I\otimes s^{j,r},
\end{equation}
where \(I\) is the identity on \(H^{q}\).
We do the same for \(D^{j,r}:H^{q}\formspace[]{j,r} \to
H^{q-1}\formspace[]{j+1,r}\), with
\begin{equation}\label{eq:D-map}
  D^{j,r}\coloneqq d^{j}\otimes I,
\end{equation}
where \(I\) is the identity on \(\altform{r}\).

Combining all the previous notation, we can now write the BGG diagram
\begin{equation} \label{eq:formbgg}
  \formbgg,
\end{equation}
where each row is assumed to be a bounded Hilbert complex.

\begin{prop}
  For any row \(r\) of diagram \eqref{eq:formbgg}, we have
  \begin{equation}
    \dim \cohomo^j(\krformspace{H^{q-r-\bullet}}{\bullet, r}) =
    \begin{cases}
      \dim \altform{r}, & j = 0, \\
      0, & j = 1,\dots, \manidim.
    \end{cases}
    \label{eq:row-cohomology}
  \end{equation}
  \label{prop:row-cohomology}
\end{prop}
\begin{proof}
  To prove the first branch of \eqref{eq:row-cohomology}, we have
  \begin{align*}
    \dim \cohomo^0(\krformspace{H^{q-r-\bullet}}{\bullet, r})
    &=
    \dim \kernel{D^{0, r}} = \dim \kernel{d^{0} \otimes I} = \dim \altform{r},
  \end{align*}
  where the last equality follows from \(\domain\) being a hypercube and the kernel of
  $d^0$ being constants \cite{Costabel2010}.
  For the same reason, the cohomology vanishes for \(j=1,\dots,\manidim\), giving the
  second
  branch.
\end{proof}

\subsection{BGG Complexes}\label{subsec:bgg-complexes}

We proceed to show how diagram \eqref{eq:formbgg} can be used to derive new complexes.
The central idea is to take two rows of the diagram, and apply the construction of
\cite{Arnold2021}, in such a way that the cohomology of the output complex can be
related to that of the original complexes.
Because the regularity \(q\) is arbitrary, and to simplify the notation, when considering
two consecutive rows of \eqref{eq:formbgg}, we begin the complexes with regularities \(q\)
and \(q-1\), instead of \(q-r\) and \(q-r-1\). We will do so throughout the rest of the
paper.

We begin with
\begin{equation*}
  \formbggrows.
\end{equation*}
Two conditions are required for the construction to work:
\begin{itemize}
  \item Injectivity/surjectivity:
    \begin{align*}
      \begin{split}
        \exists J \in \{0,\dots,\manidim-1\}: S^{j, r+1}\text{ is }
        \begin{cases*}
          \text{injective}, & \(\forall j \in \{0,\dots,J\}\), \\
          \text{surjective}, & \(\forall j \in \{J,\dots,\manidim - 1\}\).
        \end{cases*}
      \end{split}
    \end{align*}
  \item Anti-commutativity:
    \[
      S^{j+1, r+1} D^{j,r+1} = -D^{j+1, r}S^{j, r+1}.
    \]
\end{itemize}
Note that \(S^{J,r+1}\) is bijective from the above conditions.
If these two conditions are satisfied, we can define the spaces
\[
  \Upsilon^{j, r} \coloneqq
  \begin{cases*}
    H^{q-j} \otimes \image{s^{j-1,r+1}}^{\perp} \, &
    \(\forall j \in \{0,\dots, J\}\), \\
    H^{q-j-1} \otimes \kernel{s^{j,r+1}}, & \(\forall j \in
    \{J+1,\dots, \manidim\}\),
  \end{cases*}
\]
where \(\perp\) denotes the orthogonal complement, taken inside \(\altform[]{j,r}\), and the
operators
\[
  \mathfrak{D}^{j, r} \coloneqq
  \begin{cases*}
    \left(I \otimes P_{\image{s^{j,r+1}}^{\perp}}\right)D^{j, r} \, &
    \(\forall j \in \{0,\dots, J-1\}\), \\
    D^{J, r+1}\left(S^{J, r+1}\right)^{-1}D^{J, r}, & \(j = J \), \\
    D^{j, r+1}, & \(\forall j \in \{J+1,\dots, \manidim\}\),
  \end{cases*}
\]
where \(P_{A}\) denotes an orthogonal projection onto \(A\).
We also adopt the convention \(s^{-1,r+1} = 0\), so that \(\Upsilon^{0,r} =
\krformspace{H^{q}}{0, r}\).
For \(j = 0,\dots,J-1\), this projection is well-defined since
\(\image{s^{j,r+1}}\) is finite-dimensional, hence closed, and it ensures that
\(\mathfrak{D}^{j,r}\) maps \(\Upsilon^{j,r}\) to \(\Upsilon^{j+1,r}\).
For \(j = J,\dots,\manidim\) the anti-commutativity property and \eqref{eq:D-map}
ensure that the kernels are preserved under \(\mathfrak{D}^{j, r}\).
Therefore, it is possible to define the complex
\[
  \Upsilon^{0, r} \xrightarrow{\mathfrak{D}^{0,r}} \Upsilon^{1, r}
  \xrightarrow{\mathfrak{D}^{1,r}} \cdots \xrightarrow{\mathfrak{D}^{\manidim-1,
  r}} \Upsilon^{\manidim, r}.
\]

We restate here a key result from \cite{Arnold2021} which will be used to prove
one of our main results in \cref{thm:exact-bgg}.
\begin{thm}\label{thm:output-cohomology}
  The output complex \(\Upsilon^{\bullet, r}\) is a bounded Hilbert complex such that
  \begin{equation*}
    \dim \cohomo^j(\Upsilon^{\bullet, r}) =
    \begin{cases}
      \dim \altform{r} + \dim \altform{r+1}, & j = 0, \\
      0, & j = 1,\dots, \manidim.
    \end{cases}
  \end{equation*}
\end{thm}
\begin{proof}
  The result follows from \cite[Theorem 6]{Arnold2021}, \cite[Lemma 5]{Arnold2021}, and
  \cref{prop:row-cohomology}.
\end{proof}

The construction detailed in this section will be adapted in the remainder of the paper to
BGG complexes constructed with HB-splines.
The results consist of showing that a diagram analogous to \eqref{eq:formbgg} is
well-defined for HB-splines, and that the corresponding linking maps satisfy the required
properties, culminating in \cref{thm:exact-bgg}.

\section{Spline Spaces}
\label{sec:splines}

Before providing a full description of the hierarchical BGG construction in
\cref{sec:hierarchical-bgg}, we introduce all the necessary function spaces and their bases,
starting with B-splines. We first consider univariate constructions in
\cref{subsec:bsplines}
and subsequently extend them to multivariate spaces using tensor products in
\cref{subsec:tpsplines}. The hierarchical setting is laid out in \cref{subsec:hier-spaces}
using the standard selection algorithm to define HB-splines, before finishing with the
HB-spline BGG diagram, and an example output complex in \cref{subsec:2d-example}.
We conclude
the section by introducing the macro-elements that form the cornerstone of our allowed
refinement patterns in \cref{subsec:macro}.

Keeping in line with the restriction on \(\domain\), all the definitions will be presented
for unit hypercubes \(\left(0,1\right)^{\manidim}\), but they extend immediately to
arbitrary hyperrectangular domains.

\subsection{B-splines}\label{subsec:bsplines}

Consider the unit interval \(\mathcal{I}\coloneqq \left(0, 1\right)\), and let
\(\bv{\brksymb}\coloneqq\{0=\brk{0},\dots,\brk{m}=1\}\) be a strictly increasing
sequence, called
breakpoints, that partitions \(\mathcal{I}\) into \(m\) elements.
Given a smoothness vector \(\boldsymbol{s}\), we can define the space
\(\bspspace^{p}_{\boldsymbol{s}}\) of degree-\(p\) piecewise polynomials with
inter-element smoothness
\(\boldsymbol{s}\), meaning they are \(C^{s_e}\) smooth at \(\brk{e}\), for
\(e=1,\dots,m-1\).
Note that \(s_e \in \{-1,\dots,p-1\}\), where \(s_e=-1\) corresponds to discontinuity across
element interfaces.

A basis for \(\bspspace^{p}_{\boldsymbol{s}}\), of interest to this work, is the B-spline
basis \(\bspbasis^{p}_{\boldsymbol{s}}\).
Interested readers can find more details about this choice of basis and its properties in
\cite{Boor2001, Hughes2005, Schumaker2007}.
Letting \(\tilde{m} \coloneqq \dim \bspspace^{p}_{\boldsymbol{s}}\), the B-spline basis
can be defined, using the Cox--de Boor recursion formula \cite{Cox1972, Boor1972}, through
a knot-vector \(\Knotsymb\coloneqq
\left(\knotsymb_0,\dots,\knotsymb_{\tilde{m}+p}\right)\), which is a non-decreasing
sequence such that \(\knotsymb_{i} \in \bv{\brksymb}\) for \(i=0,\dots,\tilde{m}+p\),
and \(\knotsymb_i\) appears with multiplicity \(p - s_e\) whenever \(\knotsymb_i =
\brk{e}\) for some \(e \in \{1,\dots,m-1\}\).
We assume that the multiplicity of the first and last knots is \(p+1\).

One important characteristic of B-splines is their local support. This property is used
repeatedly in \cref{sec:hierarchical-bgg}, so we recall the support explicitly.
Throughout, \(\supp{B}\) denotes the open support and \(\csupp{B}\) its closure.
Given \(i \in \{0,\dots,\tilde{m}-1\}\) and the corresponding basis function \(\bsp_{i}
\in \bspbasis^p_{\bv{s}}\), we have
\[
  \supp{\bsp_{i}} = (\knot{i}, \knot{i+p+1}).
\]

\subsection{Tensor-Product B-splines}\label{subsec:tpsplines}

Building on \cref{subsec:bsplines}, we introduce tensor-product spaces. The first
part of this section will cover the definition of tensor-product B-splines, and the second
will use them to define discrete differential form spaces.

We take a sequence of knot-vectors \(\Knotsymb_{1},\dots,\Knotsymb_{ \manidim}\), defined
over unit intervals \(\mathcal{I}_1,\dots,\mathcal{I}_{\manidim}\), one for each spatial
dimension, thus defining \(\manidim\) univariate function spaces
\(
  \bspspace^{\poly{1}}_{\boldsymbol{s}_1}, \dots,
  \bspspace^{\poly{\manidim}}_{\boldsymbol{s}_\manidim}.
\)
Setting \(\bv{p}\coloneqq(\poly{1}, \dots,\poly{\manidim})\) and
\(\bv{s}\coloneqq (\boldsymbol{s}_1, \dots, \boldsymbol{s}_{\manidim})\), we define
\[
  \bspspace^{\bv{p}}_{\bv{s}} \coloneqq
  \bspspace^{\poly{1}}_{\boldsymbol{s}_1} \otimes \cdots \otimes
  \bspspace^{\poly{\manidim}}_{\boldsymbol{s}_\manidim}.
\]
From now on, we refrain from using \(\bv{s}\) in the notation for the B-spline spaces, since
this is fixed by the knot-vectors and usually clear from context.
Accordingly, we write \(\bspspace^{\bv{p}} \coloneqq \bspspace^{\bv{p}}_{\bv{s}}\).

We can also write \(\krformspace{\bspspace^{\bv{p}}}{j,r}\), but it will be useful to
define a related set of differential form spaces, whose polynomial degree and smoothness
depend on \(j\) and \(r\).
To simplify the notation, we will write \(\bv{1}j\) to denote the vector whose entries equal
\(j\).
The polynomial degree and smoothness are linked through the knot multiplicities.
Consequently, reducing the polynomial degree by \(\bv{j}\) also reduces the smoothness
accordingly, while retaining the interior knot multiplicities.
More precisely, if \(\bspspace^{\bv{p}} = \bspspace^{\bv{p}}_{ \bv{s}}\) then
\(\bspspace^{\bv{p} - \bv{j}} = \bspspace^{p_{1} - j_1}_{\bv{s}_1-\bv{1}j_1} \otimes \cdots
\otimes \bspspace^{p_{\manidim} - j_\manidim}_{\bv{s}_\manidim-\bv{1}j_\manidim}\).
Then, we have
\begin{equation}
  \label{eq:tp-form-space}
  \begin{aligned}
    \krformspace[\left(\domain\right)]{\bspform^{\bv{p}}}{j,r} &\coloneqq
    \bigoplus_{\bv{j} \in X_{j}, \bv{r} \in X_{r}}
    \krformspace[\left(\mathcal{I}_1\right)]{\bspspace^{p_1 - j_1 - r_1}}{j_1, r_1}
    \otimes \cdots \otimes
    \krformspace[\left(\mathcal{I}_\manidim\right)]{\bspspace^{p_\manidim - j_\manidim -
    r_\manidim}}{j_\manidim, r_\manidim} \\
    &= \bigoplus_{\bv{j} \in X_{j}, \bv{r} \in X_{r}}
    \bspspace^{\bv{p} - \bv{j} - \bv{r}}
    \formspace[]{\bv{j},\bv{r}}(\domain),
  \end{aligned}
\end{equation}
where the second line follows from the tensor-product structure of \(\domain\), and
\[
  \formspace{\bv{j}, \bv{r}} \coloneqq
  \formspace[\left(\mathcal{I}_1\right)]{j_1, r_1} \otimes \cdots \otimes
  \formspace[\left(\mathcal{I}_\manidim\right)]{j_\manidim, r_\manidim}.
\]
Because the domain \(\domain\) is always clear from context, we will henceforth omit it from
the notation.

\begin{rem}\label{rem:regularity}
  If one wants to discretize every space in \eqref{eq:formbgg} using
  \eqref{eq:tp-form-space}, then the spline spaces must satisfy \(p_k \geq 2\), for
  \(k=1,\dots,\manidim\), and \(s_e \geq 1\) at every interior breakpoint, i.e.,
  \[
    \krformspace{\bspform^{\bv{p}}}{0,0} \subset \krformspace{C^1}{0,0}.
  \]
  Indeed, \(\krformspace{\bspform^{\bv{p}}}{n,n} = \bspspace^{\bv{p} - \bv{1} - \bv{1}}
  \formspace[]{n,n}\) has degree \(p_k - 2\) and smoothness \(s_e - 2\) in each direction,
  which must satisfy \(p_k - 2 \geq 0\) and \(s_e - 2 \geq -1\).
  This is easily achieved with B-splines.
\end{rem}

\subsection{Hierarchical B-splines}\label{subsec:hier-spaces}

In \cref{subsec:tpsplines} we have defined tensor-product B-spline spaces. We now extend
this construction to define hierarchical B-spline spaces.
To start, we introduce the notion of levels.
Let \(\level \in \NN\) be such that \(0\leq \level \leq L\), where \(L\) is
the index of the finest level. To each of these levels, we will associate a given
tensor-product B-spline space, as defined in \cref{subsec:tpsplines} --- under certain
conditions.
We begin by requiring level-wise nestedness of the spaces. In other words, we consider
sequences of tensor-product spaces such that \(\bspspace^{\bv{p}}_{0} \subseteq \cdots
\subseteq \bspspace^{\bv{p}}_{L}\). Note that since the spaces are nested, so are their
corresponding dimension-wise breakpoints \(\bv{\brksymb}_{\level, k}\), and knot-vectors
\(\knotvec{\level, k}\).
To define where hierarchical refinement will take place, we also need a nested set of closed
domains \(\overline{\domain}\eqqcolon \domain_{0} \supseteq \cdots \supseteq
  \domain_{L} \supseteq
\domain_{L+1}=\emptyset\), such that \(\domain_{\level} \subset \RR^{\manidim}\).
We place an assumption on the refinement that is standard in HB-spline constructions.
\assumptionbox{
  We assume that each finer level is obtained by uniform \(k_\ell\)-adic refinement of
  each knot span in each dimension, \(k_\ell \geq 2\), while retaining interior knot
  multiplicities.
  Moreover, we assume that \(p_k\) may vary per dimension \(k=1,\dots,\manidim\), but is
  constant between levels. Following \cref{rem:regularity}, we also assume \(p_k \geq 2\)
  and interior smoothness \(s_e \geq 1\) at every level.
}{\label{assum:iadic-refinement}}

We follow a standard construction for the hierarchical basis \cite{Kraft1998}, which is
defined recursively as follows:
\begin{enumerate}
  \item Initialization: Let \(\hbbasis^{\bv{p}}_{0} \coloneqq \bspbasis^{\bv{p}}_{0}\).
  \item Recursion: For \(\ell = 1, \dots, L\), \(\hbbasis^{\bv{p}}_{\ell} \coloneqq
    \hbbasis_{A,\ell} \cup \hbbasis_{B,\ell}\), where
    \begin{align*}
      \hbbasis_{A,\ell} &\coloneqq \left\{
        B \in \hbbasis^{\bv{p}}_{\ell-1} : \supp{B} \not \subseteq \domain_{\ell}
      \right\}, \\
      \hbbasis_{B,\ell} &\coloneqq \left\{
        B \in \bspbasis^{\bv{p}}_{\ell} : \supp{B} \subseteq \domain_{\ell}
      \right\}.
    \end{align*}
\end{enumerate}
The hierarchical space is defined as the span of the hierarchical basis
\(\hbspace^{\bv{p}}_{\level}\coloneqq \bspan{\hbbasis^{\bv{p}}_{\level}}\), and
we will write
\(\hbspace^{\bv{p}}\coloneqq \hbspace^{\bv{p}}_{L}\) to denote the highest non-trivial
refinement level.
This space no longer has a tensor-product structure; nonetheless, we can extend
\eqref{eq:tp-form-space} naturally to this setting by replacing the tensor-product spaces
with their hierarchical equivalents:
\begin{equation}\label{eq:hb-form-space}
  \krformspace{\hbform^{\bv{p}}}{j,r} \coloneqq \bigoplus_{\bv{j} \in X_{j}, \bv{r}
  \in X_{r}} \hbspace^{\bv{p} - \bv{j} - \bv{r}} \formspace[]{\bv{j}, \bv{r}}.
\end{equation}

Now we have all the ingredients required to discretize \eqref{eq:formbgg} in the
hierarchical setting.
This yields the HB-spline BGG diagram,
\begin{equation}\label{eq:hbbgg}
  \hbbgg{\bv{p}}.
\end{equation}

\begin{rem}\label{rem:hierarchical-mesh}
  We will be defining the refinement domains under \cref{assum:refinement-domains}, so
  every hierarchical space in \eqref{eq:hbbgg} is defined over the same hierarchical mesh.
\end{rem}

The definition of the exterior derivatives \(D^{j,r}\) in \eqref{eq:hbbgg} follows from
\eqref{eq:formbgg} directly by restricting their continuous counterparts to the discrete
spaces.
This restriction is well-defined because HB-splines built on refinement domains satisfying
our assumptions are such that \(\partial_{k}\hbspace^{\bv{p}-\bv{m}} \subseteq
\hbspace^{\bv{p}-\bv{m}-\bv{\delta}_{k}}\); see \cite{Evans2018}.
To see the well-definedness of the algebraic linking maps \(S^{j,r}\) in
\eqref{eq:hbbgg} from one hierarchical space to another, we recall \cref{lem:grading}. Since
\(s^{j,r}\) preserves the multi-degree \(\bv{m} = \bv{j}(\bv{\sigma}) + \bv{r}(\bv{\tau})\),
we have that, given \(B \in \hbspace^{\bv{p}-\bv{j}(\bv{\sigma})-\bv{r}(\bv{\tau})}\), every
component of \(S^{j,r}\left(B \otimes dx^{\bv{\sigma}} \otimes dx^{\bv{\tau}}\right)\) has
the same coefficient space as \(B\). The same observation shows that the orthogonal
projection appearing in \(\mathfrak{D}^{j,r}\) is block-diagonal with respect to \(\bv{m}\),
so that the output spaces \(\Upsilon^{j,r}\) built from \eqref{eq:hbbgg} are again HB-spline
spaces. The next result shows that the maps also satisfy the required
injectivity/surjectivity criteria.

\begin{prop}\label{prop:inj/surj}
  Consider two rows of \eqref{eq:hbbgg},
  \[
    \hbbggrows{\bv{p}}.
  \]
  Then, each discrete linking map \(S^{j,r+1}\) is injective (resp.\ surjective) whenever
  its continuous counterpart in \eqref{eq:formbgg} is.
\end{prop}
\begin{proof}
  If the continuous \(S^{j,r+1}\) is injective, then it is immediate that the
  discrete linking map acting on a subspace is also injective.
  To prove surjectivity, consider \(\omega \in
  \krformspace{\hbform^{\bv{p}}}{j+1, r}\).
  By linearity of the linking maps \eqref{eq:S-map}, and given \eqref{eq:hb-form-space},
  we can assume without loss of generality that
  \[
    \omega = B \otimes dx^{\bv{\sigma}} \otimes dx^{\bv{\tau}},
  \]
  for some \(B \in \hbspace^{\bv{p} - \bv{j}(\bv{\sigma}) - \bv{r}(\bv{\tau})},
  \bv{\sigma} \in \Sigma(j+1, n), \bv{\tau} \in \Sigma(r, n)\).

  Since \(S^{j, r+1} = I \otimes s^{j, r+1}\) is surjective between the continuous spaces,
  so is the map \(s^{j, r+1} : \altform[]{j, r+1} \rightarrow \altform[]{j+1, r}\).
  Recalling \cref{lem:grading}, this implies that \(s^{j,r+1}_{\bv{m}}\) is surjective
  onto \(\altform[]{j+1,r}_{\bv{m}}\). Therefore, \(\exists\, \mu \in \altform[]{j,
  r+1}_{\bv{m}}\) such that \(s^{j, r+1}(\mu) = dx^{\bv{\sigma}} \otimes dx^{\bv{\tau}}
  \in \altform[]{j+1, r}_{\bv{m}}\).

  Since \(\mu \in \altform[]{j,r+1}_{\bv{m}}\), it is a linear combination of basis
  elements \(dx^{\bv{\sigma}'} \otimes dx^{\bv{\tau}'}\) with \(\bv{j}(\bv{\sigma}') +
  \bv{r}(\bv{\tau}') = \bv{m} = \bv{j}(\bv{\sigma}) + \bv{r}(\bv{\tau})\).
  Hence, by \eqref{eq:hb-form-space}, every component of \(B \otimes \mu\) has its
  coefficient in \(\hbspace^{\bv{p} - \bv{m}}\), so that \(B \otimes \mu \in
  \krformspace{\hbform^{\bv{p}}}{j, r+1}\) and \(S^{j,r+1}(B \otimes \mu) = B \otimes
  s^{j,r+1}(\mu) = \omega\).
\end{proof}

\subsection{A Two-Dimensional Example}\label{subsec:2d-example}

We now illustrate the construction of a BGG complex in two dimensions. Further examples can
be found in \cite{Arnold2021, Bonizzoni2024}.

The first step is to specialize diagram \eqref{eq:hbbgg} to the current setting, where
\(n=2\). For the purposes of this example, we avoid using the language of differential
forms. As such, we will write all the linking maps explicitly as algebraic operators, and
convert the spaces and exterior derivatives to their vector proxies. This brings us
to the following diagram:
\begin{equation}\label{eq:twodbgg}
  \twodhbbgg{.}
\end{equation}

One example that can be derived from this diagram is the Hessian complex --- also called the
rotated elasticity complex.
It is obtained by using \(I\) as the bijective map between the first two rows of
\eqref{eq:twodbgg}, resulting in the following output complex:
\begin{equation}\label{eq:2d-elasticity-complex}
  \elasticitycomplex{\hbspace},
\end{equation}
where
\begin{equation}
  \bv{\Sigma} \coloneqq
  \begin{pmatrix}
    \hbspace^{\bv{p}-(2,0)} &  \hbspace^{\bv{p}-(1,1)} \\
    \hbspace^{\bv{p}-(1,1)} &  \hbspace^{\bv{p}-(0,2)}
  \end{pmatrix}
  \cap
  \mathbb{S}^{2\times2},
\end{equation}
and \(\mathbb{S}^{2\times 2} \cong \RR^3\) is the space of symmetric \(2\times 2\) tensors.

\subsection{Macro-Elements}
\label{subsec:macro}

The a priori refinement necessary to ensure structure-preservation is now introduced, and is
summarized in \cref{assum:refinement-domains}. It relies on the refinement domains being
given in terms of macro-elements, more specifically, groups of \((\bv{p}+\bv{1})\) elements.

\begin{defn}[\qbox{\bv{q}}]\label{def:qbox}
  Given \(\bv{q} \in \NN^{\manidim}_{+}\), we assume that for every \(\level = 0, \dots,
  L\) there exists \(\bv{\lambda}_{\level} \in \NN^{\manidim}_{+}\)
  such that \(\bv{\brksymb}_{\level, k}\) consists of \(q_{k}\lambda_{\level, k} + 1\)
  breakpoints.

  Then, given \(\bv{i}\) such that \(i_{k} \in \{0, \dots, \lambda_{\level, k} - 1\}\) we
  define the \(\bv{q}\)-interval
  \[
    \mathcal{I}^{q_k}_{i_k, \level, k} \coloneqq
    (\brk{q_{k}i_{k}, \level, k}, \brk{q_{k}(i_{k}+1), \level, k}).
  \]
  We denote the collection of these intervals by
  \[
    \mathcal{I}^{q_k}_{\level, k} \coloneqq \left\{
      \mathcal{I}^{q_k}_{i_k, \level, k} : i_{k} = 0, \dots, \lambda_{\level, k} - 1
    \right\}.
  \]
  Moreover, we define the \qbox{\bv{q}} \(\meshel^{\bv{q}}_{\bv{i}, \level} \coloneqq
  \bigtimes_{k=1}^{\manidim} \mathcal{I}^{q_k}_{i_k, \level, k}\).
\end{defn}

\begin{defn}[\qmesh{\bv{q}}]\label{def:qmesh}
  Given \(\bv{q}\) as in \cref{def:qbox} and \(0\leq \level \leq L\), we can define the
  \qmesh{\bv{q}} of level \(\level\)
  \begin{equation*}
    \mesh^{\bv{q}}_{\level} \coloneqq \left\{\meshel^{\bv{q}}_{\bv{i}, \level}:
      i_{k} = 0, \dots, \lambda_{\level, k} - 1,\, k = 1,\dots,\manidim
    \right\}.
  \end{equation*}
  Moreover, we define the hierarchical \qmesh{\bv{q}} as
  \begin{equation*}
    \mesh^{\bv{q}} \coloneqq \bigcup_{\level \in \{0,\dots,L\}}\left\{
      \meshel \in \mesh^{\bv{q}}_{\level}: \meshel \subseteq \domain_{\level} \wedge
      \meshel \not \subseteq\domain_{\level+1}
    \right\}.
  \end{equation*}
\end{defn}

\assumptionbox{
  We will assume that
  \begin{equation*}
    \domain_{\level+1} = \bigcup_{\meshel \in \mathscr{Q}_\level}\overline{\meshel},
  \end{equation*}
  where \(\mathscr{Q}_\level \subseteq \mesh^{\bv{p}+\bv{1}}_{\level}\).
}{\label{assum:refinement-domains}}

In other words, every refinement region is assumed to consist of complete
\qbox{(\bv{p}+\bv{1})}es.

\section{Hierarchical BGG Complexes}\label{sec:hierarchical-bgg}

A crucial step in extending \cref{thm:output-cohomology} to complexes extracted from
\eqref{eq:hbbgg} is showing that every row has the expected cohomology.
We extend the arguments of \cite{Dijkstra2026} to all reduced polynomial degrees appearing
in the diagram. For vector-valued forms, we do so by first writing each row as a direct sum
of scalar-valued de Rham complexes.
\begin{prop}\label{prop:direct-sum-decomp}
  Let \((\krformspace{V}{\bullet}, d^{\bullet})\) be a Hilbert complex.
  If there exist an integer \(m\geq 1\) and complexes
  \((\krformspace{V_{\alpha}}{\bullet},\, d_{\alpha}^{\bullet})_{\alpha=1}^{m}\) such
  that, as cochain complexes,
  \begin{equation}\label{eq:complex-direct-sum}
    \krformspace{V}{\bullet}
    \cong \bigoplus_{\alpha=1}^{m}
    \krformspace{V_{\alpha}}{\bullet},
  \end{equation}
  then
  \begin{equation*}
    \cohomo^{j}(\krformspace{V}{\bullet}) \cong
    \bigoplus_{\alpha=1}^{m}
    \cohomo^{j}(\krformspace{V_{\alpha}}{\bullet}),
    \quad j=0,\dots,\manidim.
  \end{equation*}
  In particular, if all the complexes in the decomposition have trivial \(j\)-th
  cohomology, then so does \(\krformspace{V}{\bullet}\).
\end{prop}
\begin{proof}
  Under the cochain isomorphism \eqref{eq:complex-direct-sum}, both kernels
  and images decompose componentwise:
  \[
    \begin{aligned}
      \ker\!\left(\bigoplus_\alpha d_\alpha^j\right)
      &=\bigoplus_\alpha\ker d_\alpha^j,\\
      \operatorname{im}\!\left(\bigoplus_\alpha d_\alpha^{j-1}\right)
      &=\bigoplus_\alpha\operatorname{im}d_\alpha^{j-1}.
    \end{aligned}
  \]
  Taking quotients proves the claimed cohomology decomposition.
  Therefore, if each summand complex is exact in degree \(j\), this also implies that
  \(\cohomo^{j}(\krformspace{V}{\bullet})=0\).
\end{proof}

We now show that the rows of \eqref{eq:hbbgg} decompose as required by
\cref{prop:direct-sum-decomp}.

\begin{lem}[Row decomposition]\label{lem:row-decomp}
  Every row of \eqref{eq:hbbgg} is isomorphic to a finite direct sum of scalar-valued
  complexes. More precisely, the row indexed by \(r\) is isomorphic to the direct sum,
  over
  \(\bv{r} \in X_{r}\), of the HB-spline de Rham complexes of degree \(\bv{p}-\bv{r}\).
\end{lem}
\begin{proof}
  Let \(r\) be fixed, and for each \(\bv{r} \in X_{r}\) define
  \[
    \form{C}^{j}_{\bv{r}} \coloneqq \bigoplus_{\bv{j} \in X_{j}}
    \hbspace^{\bv{p} -\bv{j} -\bv{r}}\formspace[]{\bv{j}, \bv{r}},\quad
    j=0,\dots,\manidim.
  \]
  From \eqref{eq:hb-form-space} it is clear that
  \[
    \krformspace{\hbform^{\bv{p}}}{j, r} \cong
    \bigoplus_{\bv{r} \in X_r} \bigoplus_{\bv{j} \in X_j}
    \hbspace^{\bv{p} -\bv{j} -\bv{r}}\formspace[]{\bv{j}, \bv{r}}
    = \bigoplus_{\bv{r} \in X_r} \form{C}^{j}_{\bv{r}}.
  \]
  Next, we need to show that the differential \(D^{j, r}\) respects the direct sum
  decomposition.
  Any element \(\omega\) of \(\form{C}^{j}_{\bv{r}}\) is a sum of terms lying in
  \[
    \hbspace^{\bv{p} - \bv{j} - \bv{r}}
    \formspace[]{\bv{j}, \bv{r}},\ \bv{j} \in X_{j}.
  \]
  Recalling the definition of \(\formspace[]{\bv{j}, \bv{r}}\) from
  \eqref{eq:tp-form-space}, the definition of the exterior derivative
  \eqref{eq:exterior-derivative}, and the fact that \(D^{j, r} = d^{j} \otimes I\), we see
  that \(D^{j,r}\) maps each such term into a sum of terms lying in
  \[
    \hbspace^{\bv{p} - \left(\bv{j}+\bv{\delta}_{k}\right) - \bv{r}}
    \formspace[]{\bv{j}+\bv{\delta}_{k}, \bv{r}}, \qquad k \ \text{ such that } \
    j_{k} = 0.
  \]
  Thus, we conclude that \(D^{j, r}\left(\form{C}^{j}_{\bv{r}}\right) \subseteq
  \form{C}^{j+1}_{\bv{r}}\), and that \(\form{C}^{\bullet}_{\bv{r}}\) can be
  identified with a subcomplex of \(\krformspace{\hbform^{\bv{p}}}{\bullet,
  r}\) via a canonical inclusion \(\iota_{\bv{r}}\).
  This gives us a collection of subcomplexes whose intersections vanish, and by
  construction every basis element of
  \(\krformspace{\hbform^{\bv{p}}}{\bullet, r}\) appears in exactly one of the
  \(\form{C}^{j}_{\bv{r}}\), \(\bv{r} \in X_{r}\). As shown above, \(D^{j, r}\)
  restricts to
  each summand. As such, we have
  \[
    \krformspace{\hbform^{\bv{p}}}{\bullet, r} \cong \bigoplus_{\bv{r} \in X_r}
    \iota_{\bv{r}}\left(\form{C}^{\bullet}_{\bv{r}}\right).
  \]
\end{proof}

In the proofs that follow, we denote by \(\bv{r}\) the polynomial reduction factor
associated with each row of \eqref{eq:hbbgg}. Specifically, this means that
\(\bv{r}=\bv{r}(\bv{\tau}) \in \{0,1\}^{\manidim}\).
Moreover, the proofs only require manipulating basis functions from consecutive levels.
Consequently, we will make extensive use of the following set:
\[
  \Bll{\bv{p}-\bv{r}} \coloneqq \left\{
    \bsp \in \bspbasis^{\bv{p}-\bv{r}}_{\level}  :
    \supp{\bsp} \subseteq \domain_{\level+1}
  \right\}.
\]
To simplify the notation further, we write \(\sbsp_{\bv{i}}^{\bv{r}}\coloneqq
\bsp^{\bv{p}-\bv{r}}_{\bv{i}} \in \bspbasis^{\bv{p}-\bv{r}}_{\level}\) when the polynomial
degree \(\bv{p}\) and level \(\level\) are clear from context.

\begin{defn}[Grid {\cite[Definition 12]{Dijkstra2026}}]
  \label{def:grid}
  Given two vectors \(\bv{b}, \bv{f} \in \NN^\manidim\), where \(b_k \leq
  f_k\) for \(k = 1,\dots,\manidim\), we define a grid \(\mathcal{G}\) as:
  \[
    \mathcal{G} \coloneqq \left\{
      \bv{i} \in \NN^\manidim : b_{k} \leq i_{k} \leq f_{k}, k = 1,\dots,\manidim
    \right\}.
  \]
\end{defn}

\begin{defn}[Chain]
  Let \(\bv{i}^1, \bv{i}^2 \in \NN^\manidim\) be two vectors. We say that
  \linebreak\(\left\{
  \bv{c}_i \in \NN^\manidim : i = 0, \dots, k \right\}\) is a chain when \(\bv{c}_0 =
  \bv{i}^1, \bv{c}_k = \bv{i}^2\) and \(\abs{\bv{c}_i - \bv{c}_{i-1}}_1 = 1, \forall i \in
  \{1,\dots,k\}\).
\end{defn}

\begin{defn}[Shortest Chain]
  If a chain \(\{\bv{c}_{i}\}_{i=0,\dots,k}\) between two vectors \(\bv{i}^1,
  \bv{i}^2 \in \NN^\manidim\) is such that
  \[
    \sum_{i=1}^{k} \abs{\bv{c}_{i}-\bv{c}_{i-1}}_1 = \abs{\bv{i}^1 - \bv{i}^2}_1,
  \]
  then we say that \(\{\bv{c}_{i}\}_{i=0,\dots,k}\) is a shortest chain.
\end{defn}

\begin{lem}[Minimal intersection]\label{lem:mint}
  Let \(\sbsp^{\bv{r}}_{\bv{i}^1}, \sbsp^{\bv{r}}_{\bv{i}^2} \in \Bll{\bv{p}-\bv{r}}\) be
  such that there exist \(\bv{t}\) and \(k_0\) satisfying
  \begin{align}\label{eq:mint}
    \begin{split}
      \csupp{\sbsp^{\bv{r}}_{\bv{i}^1}} \cap
      \csupp{\sbsp^{\bv{r}}_{\bv{i}^2}} &\supseteq \bigtimes^{\manidim}_{k=1}
      I_{k},\\
      I_{k} &\coloneqq
      \begin{cases*}
        \left(\brk{t_k, \level+1, k}, \brk{t_k+1, \level+1, k}\right) &
        \(k \neq k_0\), \\
        \left\{\brk{t_k, \level+1, k_0}\right\} & \(k = k_0\).
      \end{cases*}
    \end{split}
  \end{align}
  Then, for every \(0 \leq \level < L\), and under \cref{assum:refinement-domains}, there
  is a shortest chain \(\{\bv{c}_i\}_{i=0,\dots,m}\) between \(\bv{i}^1\) and
  \(\bv{i}^2\), such that \(\sbsp^{\bv{r}}_{\bv{c}_i} \in \Bll{\bv{p}-\bv{r}}, i =
  0,\dots,m\).
\end{lem}

\begin{proof}
  The proof closely follows that of \cite[Lemma 5]{Dijkstra2026}, with only minor
  modifications.

  We will assume \wlg that \(k_0=n\) and \(i^2_n > i^1_n\).
  Then, we define the sets of indices of level-\(\level\)
  \(\left(\bv{p}+\bv{1}\right)\)-boxes that have non-empty intersection with the supports
  of each \(\sbsp^{\bv{r}}_{\bv{i}^c},\ c=1,2\),
  \begin{equation*}
    \mathcal{G}^{E}_{c} \coloneqq  \left\{\bv{e}:\meshel^{\bv{p}+\bv{1}}_{\bv{e},
      \level} \in
      \mesh^{\bv{p}+\bv{1}}_{\level} \wedge \supp{\sbsp^{\bv{r}}_{\bv{i}^{c}}} \cap
    \meshel^{\bv{p}+\bv{1}}_{\bv{e}, \level} \neq \emptyset \right\},
  \end{equation*}
  and the sets of indices of basis functions in \(\bspbasis^{\bv{p}-\bv{r}}_{\level}\) whose
  supports are contained in the closure of the union of all elements given by the previous
  sets,
  \begin{equation*}
    \mathcal{G}^{B}_{c} \coloneqq \left\{
      \bv{i}: \sbsp^{\bv{r}}_{\bv{i}}\in
      \bspbasis^{\bv{p} - \bv{r}}_{\level} \wedge \supp{\sbsp^{\bv{r}}_{\bv{i}}}
      \subseteq \bigcup_{\bv{e} \in
      \mathcal{G}^{E}_{c}}\overline{\meshel^{\bv{p}+\bv{1}}_{\bv{e}, \level}}
    \right\}.
  \end{equation*}
  The above sets are grids, in the sense of \cref{def:grid}.
  To avoid a trivial case, we will assume that \(\mathcal{G}^{B}_{1} \cap
  \mathcal{G}^{B}_{2} = \emptyset\), since there is always a shortest chain between any
  two overlapping grids \cite[Lemma 4]{Dijkstra2026}.

  Since \(\mathcal{G}^{B}_{1} \cap \mathcal{G}^{B}_{2} = \emptyset\), no
  level-\(\level\) basis function has its support contained in both unions of boxes, and
  hence \(\mathcal{G}^{E}_{1} \cap \mathcal{G}^{E}_{2} = \emptyset\) as well; in
  particular the supports of \(\sbsp^{\bv{r}}_{\bv{i}^1}\) and
  \(\sbsp^{\bv{r}}_{\bv{i}^2}\) do not overlap.
  Let \(\knot{i, \level, \manidim}\) denote the \(i\)-th knot of the level-\(\level\)
  knot-vector of degree \(p_{\manidim} - r_{\manidim}\) in direction \(\manidim\), so that
  the \(\manidim\)-th factor of \(\supp{\sbsp^{\bv{r}}_{\bv{i}}}\) is
  \((\knot{i_{\manidim}, \level, \manidim}, \knot{i_{\manidim} + p_{\manidim} -
  r_{\manidim} + 1, \level, \manidim})\).
  Given the assumption that \(i^2_n > i^1_n\) and \eqref{eq:mint}, it follows from the
  local support of B-splines, and since the knot-vector is non-decreasing, that
  \begin{equation}\label{eq:mint-touch}
    \knot{i^1_{\manidim} + p_{\manidim} - r_{\manidim} + 1, \level, \manidim} =
    \knot{i^2_{\manidim}, \level, \manidim} = \brk{t_{\manidim}, \level+1, \manidim}.
  \end{equation}
  Define \(\kappa \coloneqq i^2_{\manidim} - i^1_{\manidim} \geq 1\).
  This is an equality between knot values: if
  \(\brk{t_{\manidim}, \level+1, \manidim}\) is repeated, \(\kappa\)
  need not equal \(p_{\manidim} - r_{\manidim} + 1\).
  Moreover, \(\exists \bv{e} \in \mathcal{G}^{E}_{1}\) such that \(\bv{e} + (0, \dots,0,
  1) \in \mathcal{G}^{E}_{2}\).
  We define two \((\manidim-1)\)-dimensional grids
  \begin{equation*}
    \tilde{\mathcal{G}}^{B}_{c} \coloneqq  \left\{
      \tilde{\bv{i}} \in \mathbb{N}^{\manidim-1} :
      (\tilde{\bv{i}}, i^c_n) \in \mathcal{G}^{B}_{c}
    \right\}.
  \end{equation*}
  By \eqref{eq:mint} we have that  \(\tilde{\mathcal{G}}^{B}_{1} \cap
  \tilde{\mathcal{G}}^{B}_{2} \neq \emptyset\), so we can invoke \cite[Lemma
  4]{Dijkstra2026} to produce a shortest chain \(\{\tilde{\bv{c}}_{0},\dots,
  \tilde{\bv{c}}_{m}\}\) between \(\tilde{\bv{i}}^1 =
  (i^{1}_{1},\dots,i^{1}_{\manidim-1}) \in \tilde{\mathcal{G}}^{B}_{1}\) and
  \(\tilde{\bv{i}}^2 = (i^{2}_{1},\dots,i^{2}_{\manidim-1}) \in
  \tilde{\mathcal{G}}^{B}_{2}\).
  Since the two endpoints lie one in each grid, the second part of
  \cite[Lemma 4]{Dijkstra2026} further provides an index \(\alpha\) such that
  \(\tilde{\bv{c}}_{i} \in
  \tilde{\mathcal{G}}^{B}_{1}\) if \(i \leq \alpha\) and \(\tilde{\bv{c}}_{i} \in
  \tilde{\mathcal{G}}^{B}_{2}\) when \(i \geq \alpha\).
  We can then construct a shortest chain \(\{\bv{c}_{i}: i = 0,\dots, m + \kappa\}\)
  between \(\bv{i}^1\) and \(\bv{i}^2\):
  \begin{equation*}
    \bv{c}_{i} \coloneqq
    \begin{cases*}
      \left(\tilde{\bv{c}}_{i}, i^{1}_{\manidim}\right), &
      \(0 \leq i \leq \alpha\),\\
      \left(\tilde{\bv{c}}_{\alpha}, i^{1}_{\manidim} + i - \alpha\right), &
      \(\alpha < i \leq \alpha + \kappa\),\\
      \left(\tilde{\bv{c}}_{i - \kappa}, i^{2}_{\manidim}\right), &
      \(\alpha + \kappa < i \leq m + \kappa\).
    \end{cases*}
  \end{equation*}
  Then, the claim follows since \(\sbsp^{\bv{r}}_{\bv{c}_{i}} \in
  \Bll{\bv{p}-\bv{r}}\) for every \(i\).
  Indeed, this is true for the two segments because \(\bv{c}_{i} \in
  \mathcal{G}^{B}_{1}\) when \(i \leq \alpha\) and \(\bv{c}_{i} \in
  \mathcal{G}^{B}_{2}\) when \(i > \alpha + \kappa\).
  For the connection between the two segments, the support of
  \(\sbsp^{\bv{r}}_{\bv{c}_{i}}\) need not lie in either grid, but, since the
  knot-vector is non-decreasing, its \(\manidim\)-th factor is contained in
  \((\knot{i^1_{\manidim}, \level, \manidim}, \knot{i^2_{\manidim} + p_{\manidim} -
  r_{\manidim} + 1, \level, \manidim})\), which by \eqref{eq:mint-touch} is covered by the
  closures of the \(\manidim\)-th factors of \(\supp{\sbsp^{\bv{r}}_{\bv{i}^1}}\) and
  \(\supp{\sbsp^{\bv{r}}_{\bv{i}^2}}\). Hence, it is
  contained in the union of the level-\(\level\)
  \(\left(\bv{p}+\bv{1}\right)\)-boxes indexed by \(\mathcal{G}^{E}_{1} \cup
  \mathcal{G}^{E}_{2}\).
  Each of those boxes meets the support of \(\sbsp^{\bv{r}}_{\bv{i}^{1}}\) or
  of \(\sbsp^{\bv{r}}_{\bv{i}^{2}}\) and, therefore, any such box must be
  contained in \(\domain_{\level+1}\) by \cref{assum:refinement-domains}.
  Hence \(\supp{\sbsp^{\bv{r}}_{\bv{c}_{i}}} \subseteq \domain_{\level+1}\), for all
  \(i\).
\end{proof}

\begin{lem}[Covering]\label{lem:cov}
  Consider a set \(\mathcal{A} \subset \Bll{\bv{p}-\bv{r}}\), and let \(\sbsp \in
  \bspbasis^{\tilde{\bv{p}}}_{\level+s}, s \in \{0,1\},\) with
  \(\tilde{p}_{k} \in \left\{p_{k}-r_{k},\, p_{k}-r_{k}-1\right\}\) for
  \(k=1,\dots,\manidim\), be such that \(\supp{\sbsp}
  \subseteq \bigcup_{\bsp \in \mathcal{A}} \csupp{\bsp}\).

  Then, for every \(0 \leq \level < L\) and under
  \cref{assum:refinement-domains}, there exists
  \(\sbsp^{\bv{r}}_{\bv{i}} \in \Bll{\bv{p}-\bv{r}}\) such that
  \(\supp{\sbsp}\subseteq
  \supp{\sbsp^{\bv{r}}_{\bv{i}}}\), and \(\supp{\sbsp^{\bv{r}}_{\bv{i}}}\) is contained in
  the smallest axis-aligned bounding box containing \(\bigcup_{\bsp \in \mathcal{A}}
  \csupp{\bsp}\).
\end{lem}
\begin{proof}
  Let \(\square = \bigtimes^{\manidim}_{k=1}[\brk{l_{k}, \level, k}, \brk{u_{k},
  \level, k}]\)
  be the smallest closed axis-aligned bounding box containing \(\bigcup_{\bsp \in
    \mathcal{A}}
  \csupp{\bsp}\).
  We will assume \wlg that \(\supp{\sbsp} \cap \supp{\bsp} \neq \emptyset, \forall \bsp
  \in \mathcal{A}\). Let \(V\) be the union of the closures of all
  \(\meshel^{\bv{p}+\bv{1}}_{\bv{e}, \level} \in \mesh^{\bv{p}+\bv{1}}_{\level}\) that
  meet \(\supp{\sbsp}\). As \(\supp{\sbsp} \subseteq \domain_{\level+1}\),
  \cref{assum:refinement-domains} gives \(V \subseteq \domain_{\level+1}\). We
  define:
  \[
    \mathcal{G}_{\sbsp} \coloneqq \left\{\bv{i}: \supp{\sbsp^{\bv{r}}_{\bv{i}}}
      \subseteq V \wedge \supp{\sbsp} \subseteq
    \supp{\sbsp^{\bv{r}}_{\bv{i}}}\right\},
  \]
  so that \(\sbsp^{\bv{r}}_{\bv{i}} \in \Bll{\bv{p}-\bv{r}}\) for every \(\bv{i} \in
  \mathcal{G}_{\sbsp}\).
  Let \(\knot{i, \level, k}\) denote the \(i\)-th knot of the level-\(\level\)
  knot-vector of degree \(p_k - r_k\) in direction \(k\), and write \(\overline{i_k}
  \coloneqq i_k + \poly{ k} - r_k + 1\), so that the \(k\)-th factor of
  \(\supp{\sbsp^{\bv{r}}_{\bv{i}}}\) is \((\knot{i_k, \level, k}, \knot{\overline{i_k},
  \level, k})\).
  We denote the \(k\)-th factors of \(\supp{\sbsp}\) and \(V\) by \(\omega_k = (x^-_k,
  x^+_k)\) and \([v^-_k, v^+_k]\), respectively.
  Note that \(\omega_k\) contains at most \(\tilde{p}_k \leq p_k - r_k\) knots \(\knot{i,
  \level, k}\), counted with multiplicity, since knot-vectors of the same level
  and different degrees retain the same interior knot multiplicities, and
  level-\(\level\) knots are also level-\((\level+1)\) knots. This is the only property of
  \(\sbsp\) used below, so the argument is insensitive to the choice \(\tilde{p}_{k} \in
  \left\{p_{k}-r_{k},\, p_{k}-r_{k}-1\right\}\).
  We now show that \(\mathcal{G}_{\sbsp} \neq \emptyset\). Fix \(k\). Since \([v^-_k,
  v^+_k]\) consists of at least \(p_k + 1\) elements, it contains at least \(p_k + 2 \geq
  p_k - r_k + 2\) knots, so if \(\overline{b_k}\) is the largest index with
  \(\knot{\overline{b_k},
  \level, k} = v^+_k\), then \(\knot{b_k, \level, k} \geq v^-_k\). If \(\knot{b_k, \level,
  k} \leq x^-_k\), we set \(j_k \coloneqq b_k\). Otherwise, let \(j_k\) be the largest
  index with \(\knot{j_k, \level, k} \leq x^-_k\). Then \(j_k < b_k\), so
  \(\knot{\overline{j_k}, \level, k} \leq v^+_k\), and \(\knot{j_k, \level, k} \geq
  v^-_k\), since \(v^-_k\) is a knot. Moreover, \(\knot{\overline{j_k}, \level, k} \geq
  x^+_k\), since the \(p_k - r_k + 1\) knots following \(\knot{j_k, \level, k}\) are
  larger than \(x^-_k\), and at most \(p_k - r_k\) of them lie in \(\omega_k\).
  In both cases, \(\omega_k \subseteq (\knot{j_k, \level, k}, \knot{\overline{j_k},
  \level, k}) \subseteq [v^-_k, v^+_k]\), so \(\bv{j} \in \mathcal{G}_{\sbsp}\).
  Given \(\bv{i} \in \mathcal{G}_{\sbsp}\), the following equivalence holds:
  \[
    \supp{\sbsp^{\bv{r}}_{\bv{i}}} \subseteq \square \Longleftrightarrow
    \begin{cases*}
      \brk{l_k, \level, k} \leq \knot{i_k, \level, k} \\
      \knot{\overline{i_k}, \level, k} \leq \brk{u_k, \level, k}.
    \end{cases*}
  \]
  In general, this condition can be violated for some set of indices \(K(\bv{i}) \subseteq
  \{1,\dots,\manidim\}\).
  Note that no direction can violate both bounds, since it would imply a support strictly
  containing the bounding interval of another spline of the same degree.
  We will assume \wlg that
  \begin{align*}
    k &\in K(\bv{i}) \Longleftrightarrow \knot{i_k, \level, k} < \brk{l_k, \level, k}.
  \end{align*}
  Therefore, given \(\bv{j} \in \mathcal{G}_{\sbsp}\), we define \(\bv{i}\) such that
  \begin{equation*}
    i_k \coloneqq
    \begin{cases*}
      j_k, & \(k \not \in K(\bv{j})\), \\
      \min\left\{i : \knot{i, \level, k} = \brk{l_k, \level, k}\right\}, & \(k \in
      K(\bv{j})\).
    \end{cases*}
  \end{equation*}
  This is well-defined, since \(\brk{l_k, \level, k}\) is the left endpoint of a support,
  and hence a knot. For \(k \in K(\bv{j})\), we have \(j_k < i_k\) and, by the choice of
  \(i_k\), every \(\sbsp^{\bv{r}}_{\bv{t}} \in \mathcal{A}\) satisfies \(t_k \geq i_k\),
  since \(\knot{t_k, \level, k} \geq \brk{l_k, \level, k}\). As the knot-vector is
  non-decreasing, this gives \(\knot{\overline{j_k}, \level, k} \leq
    \knot{\overline{i_k}, \level, k} \leq \knot{\overline{t_k}, \level, k} \leq \brk{u_k,
  \level, k}\).
  It follows that \(\supp{\sbsp^{\bv{r}}_{\bv{i}}} \subseteq \square\) and
  \(
    \supp{\sbsp} \subseteq \supp{\sbsp^{\bv{r}}_{\bv{j}}} \cap
    \operatorname{int}(\square) \subseteq
    \supp{\sbsp^{\bv{r}}_{\bv{i}}}.
  \)

  The rest of the proof will establish that \(\sbsp^{\bv{r}}_{\bv{i}} \in
  \Bll{\bv{p}-\bv{r}}\), by showing that \(\meshel^{\bv{p}+\bv{1}}_{\tilde{\bv{e}}, \level}
  \subseteq \domain_{\level + 1}\) for any \(\meshel^{\bv{p}+\bv{1}}_{\tilde{\bv{e}},
    \level} \in
  \mesh^{\bv{p}+\bv{1}}_{\level}\) such that \(\meshel^{\bv{p}+\bv{1}}_{\tilde{\bv{e}},
    \level} \cap
  \supp{\sbsp^{\bv{r}}_{\bv{i}}} \neq \emptyset\).
  Take any such \(\meshel^{\bv{p}+\bv{1}}_{\tilde{\bv{e}}, \level}\).
  We know that if \(\supp{\sbsp} \cap \meshel^{\bv{p}+\bv{1}}_{\tilde{\bv{e}}, \level} \neq
  \emptyset\) then \(\meshel^{\bv{p}+\bv{1}}_{\tilde{\bv{e}}, \level} \subseteq
    \domain_{\level +
  1}\), due to \cref{assum:refinement-domains}.
  So, suppose that \(\supp{\sbsp} \cap \meshel^{\bv{p}+\bv{1}}_{\tilde{\bv{e}}, \level} =
  \emptyset\).

  For \(k \not\in K(\bv{j})\), the \(k\)-th factor of \(\supp{\sbsp^{\bv{r}}_{\bv{i}}}\)
  equals that of \(\supp{\sbsp^{\bv{r}}_{\bv{j}}}\), and for \(k \in K(\bv{j})\) it is
  \((\brk{l_k, \level, k}, \knot{\overline{i_k}, \level, k})\), with \(\brk{l_k, \level,
  k} > \knot{j_k, \level, k} \geq v^-_k\). Hence, the \(k\)-th factor of
  \(\meshel^{\bv{p}+\bv{1}}_{\tilde{\bv{e}}, \level}\) either lies in \([v^-_k,
  v^+_k]\), in which case it meets \(\omega_k\) by the definition of \(V\), or \(k \in
  K(\bv{j})\) and it lies to the right of \(v^+_k \geq x^+_k\). Let \(M\) be the set of
  directions in which the latter occurs, which is non-empty, since
  \(\meshel^{\bv{p}+\bv{1}}_{\tilde{\bv{e}}, \level} \cap \supp{\sbsp} = \emptyset\).
  With a slight abuse of notation, consider the following equality:
  \[
    \meshel^{\bv{p}+\bv{1}}_{\tilde{\bv{e}}, \level} =
    \bigtimes^{\manidim}_{k=1} \left(
      \brk{e_{k}, \level, k}, \brk{\overline{e_k}, \level, k}
    \right).
  \]
  Then, for \(k \in M\) and every \(\sbsp^{\bv{r}}_{\bv{t}} \in \mathcal{A}\)
  it holds that
  \begin{align*}
    \knot{t_k, \level, k} < \brk{e_{k}, \level, k} \ \wedge \ \knot{i_k, \level, k} \leq
    \knot{t_k, \level, k} < \knot{\overline{i_k}, \level, k} \leq \knot{\overline{t_k},
    \level, k},
  \end{align*}
  the first inequality because \(\supp{\sbsp^{\bv{r}}_{\bv{t}}} \cap \supp{\sbsp}
  \neq \emptyset\) while the \(k\)-th factor of
  \(\meshel^{\bv{p}+\bv{1}}_{\tilde{\bv{e}}, \level}\) lies to the right of \(x^+_k\),
  and the second because \(\supp{\sbsp^{\bv{r}}_{\bv{t}}}
  \cap \supp{\sbsp} \neq \emptyset\) with both \(\supp{\sbsp^{\bv{r}}_{\bv{t}}}\) and
  \(\supp{\sbsp^{\bv{r}}_{\bv{i}}}\) contained in \(\square\).
  These, together with \(\meshel^{\bv{p}+\bv{1}}_{\tilde{\bv{e}}, \level} \cap
  \supp{\sbsp^{\bv{r}}_{\bv{i}}} \neq \emptyset\), imply
  \begin{align*}
    \left(\knot{t_k, \level, k}, \knot{\overline{t_k}, \level, k}\right) \cap
    \left(\brk{e_{k}, \level, k}, \brk{\overline{e_k}, \level, k}\right)
    \neq \emptyset.
  \end{align*}
  Now consider the non-empty open box \(U \subseteq \supp{\sbsp}\) whose \(k\)-th factor
  is \(\omega_k \cap (\brk{e_{k}, \level, k}, \brk{\overline{e_k}, \level, k})\) for \(k
  \not\in M\), and \(\omega_k\) for \(k \in M\). Since \(U \subseteq \bigcup_{\bsp \in
  \mathcal{A}} \csupp{\bsp}\), and the boundaries of these supports have empty interior,
  there is \(\sbsp^{\bv{r}}_{\bv{t}} \in \mathcal{A}\) with \(\supp{\sbsp^{\bv{r}}_{\bv{t}}}
  \cap U \neq \emptyset\). Then \(\supp{\sbsp^{\bv{r}}_{\bv{t}}}\) meets
  \(\meshel^{\bv{p}+\bv{1}}_{\tilde{\bv{e}}, \level}\) in every direction \(k \not\in M\),
  and also for \(k \in M\) by the above, so \(\supp{\sbsp^{\bv{r}}_{\bv{t}}} \cap
  \meshel^{\bv{p}+\bv{1}}_{\tilde{\bv{e}}, \level} \neq \emptyset\).
  Since \(\sbsp^{\bv{r}}_{\bv{t}} \in \mathcal{A} \subset \Bll{\bv{p}-\bv{r}}\),
  we have \(\supp{\sbsp^{\bv{r}}_{\bv{t}}} \subseteq \domain_{\level+1}\), so
  \(\meshel^{\bv{p}+\bv{1}}_{\tilde{\bv{e}}, \level}\) meets \(\domain_{\level+1}\).
  Then, by \cref{assum:refinement-domains}, \(\meshel^{\bv{p}+\bv{1}}_{\tilde{\bv{e}},
  \level} \subseteq \domain_{\level + 1}\).
\end{proof}

\begin{lem}\label{lem:exact-inputs}
  Under \cref{assum:iadic-refinement,assum:refinement-domains}, every row of
  \eqref{eq:hbbgg} satisfies
  \begin{equation*}
    \dim \cohomo^j(\krformspace{\hbform^{\bv{p}}}{\bullet, r}) =
    \begin{cases}
      \dim \altform{r}, & j = 0, \\
      0, & j = 1,\dots, \manidim.
    \end{cases}
  \end{equation*}
\end{lem}
\begin{proof}
  By \cref{lem:row-decomp}, each row of \eqref{eq:hbbgg} is a direct sum, over \(\bv{\tau}
  \in \Sigma(r,\manidim)\), of scalar-valued HB-spline de Rham complexes of degree
  \(\bv{p}-\bv{r}(\bv{\tau})\).
  By \cref{prop:direct-sum-decomp}, it is sufficient to determine the cohomology of each
  of these complexes.
  This can be done by verifying the hypotheses of \cite[Theorem 4.23]{Shepherd2024}, which
  follow from \cref{assum:iadic-refinement,assum:refinement-domains}, and
  \cref{lem:mint,lem:cov}; also see \cite[Theorem 3]{Dijkstra2026}.
\end{proof}

In \cite[Remark 5]{Bonizzoni2024}, the abstract argument of \cite{Arnold2021} was used
to provide an upper bound on the dimensions of the discrete cohomology in all degrees.
Instead, we first show that the cohomology in degree \(0\) of the output complexes can
be computed exactly by a different argument; for the cohomology in higher degrees, the
upper-bound argument suffices given exactness of the continuous complex in those degrees.
\begin{lem}[Zeroth cohomology]\label{lem:zeroth-cohomology}
  Let \(\Upsilon^{\bullet,r}_h\) be the output complex obtained from two consecutive
  rows \(r\) and \(r+1\) of \eqref{eq:hbbgg}, in the sense of
  \cref{subsec:bgg-complexes}. Then
  \begin{displaymath}
    \dim\cohomo^{0}\left(\Upsilon^{\bullet,r}_h\right) =
    \dim \altform{r} + \dim \altform{r+1}.
  \end{displaymath}
\end{lem}
\begin{proof}
  Let \(\mathfrak{K}\) be the kernel of the continuous operator \(\mathfrak{D}^{0,r}\) on
  \(\Upsilon^{0,r} = \krformspace{H^{q}}{0,r}\).
  By \cref{thm:output-cohomology}, \(\dim \mathfrak{K} = \dim \altform{r} + \dim
  \altform{r+1}\).
  The first discrete space is \(\Upsilon^{0,r}_h = \krformspace{\hbform^{\bv{p}}}{0,r}\).
  Since the operators \(D\) and \(S\) in \eqref{eq:hbbgg} are restrictions of their
  continuous counterparts by construction, the discrete \(\mathfrak{D}^{0,r}\) is the
  restriction of the continuous one, and
  \[
    \cohomo^{0}\left(\Upsilon^{\bullet,r}_h\right)
    = \mathfrak{K} \cap \Upsilon^{0,r}_h.
  \]
  To show the claimed equality, we will show that \(\mathfrak{K} \subseteq
  \Upsilon^{0,r}_h\).

  Let \(u \in \mathfrak{K}\).
  We first show that \(D^{0,r}u = S^{0,r+1}w\) for some \(w \in \kernel{D^{0,r+1}}\).
  If \(J=0\), set \(w = \left(S^{0,r+1}\right)^{-1}D^{0,r}u\).
  By definition, \(D^{0,r+1}w = \mathfrak{D}^{0,r}u = 0\).
  If \(J \geq 1\), then \(\mathfrak{D}^{0,r}u=0\) means that \(D^{0,r}u\) takes
  values in \(\image{s^{0,r+1}}\).
  Hence \(D^{0,r}u = S^{0,r+1}w\) for some \(w \in \krformspace{H^{q-1}}{0,r+1}\).
  Anti-commutativity gives
  \[
    0 = D^{1,r}D^{0,r}u
    = D^{1,r}S^{0,r+1}w
    = -S^{1,r+1}D^{0,r+1}w.
  \]
  Since \(S^{1,r+1}\) is injective for \(J \geq 1\), we again obtain \(D^{0,r+1}w=0\).
  In both cases, \(w \in \RR \otimes \altform{r+1}\), as in \cref{prop:row-cohomology}.
  Therefore \(D^{0,r}u\) is constant and every coefficient of \(u\) is a polynomial of
  total degree at most one.
  By \eqref{eq:hb-form-space}, each coefficient of \(dx^{\bv{\tau}}\) in
  \(\Upsilon^{0,r}_h\) lies in \(\hbspace^{\bv{p}-\bv{r}(\bv{\tau})}\) and, by
  \cref{rem:regularity}, these spaces include every polynomial of total degree at most
  one.
  Therefore, \(u \in \Upsilon^{0,r}_h\) and the claim follows.
\end{proof}

We conclude this section by combining the previous results into the main contribution of
this work: establishing the cohomology preservation of output HB-spline BGG complexes.

\begin{thm}
  \label{thm:exact-bgg}
  Under \cref{assum:iadic-refinement,assum:refinement-domains}, any output complex
  \(\Upsilon^{\bullet, r}_h\), \(0\leq r\leq\manidim-1\), of \eqref{eq:hbbgg}, in
  the sense of
  \cref{subsec:bgg-complexes}, satisfies
  \begin{displaymath}
    \dim\cohomo^{0}\left(\Upsilon^{\bullet, r}_h\right) = \dim \altform{r} + \dim
    \altform{r+1},
  \end{displaymath}
  and for \(j = 1,\dots, \manidim\)
  \begin{displaymath}
    \dim\cohomo^{j}\left(\Upsilon^{\bullet, r}_h\right) = 0\;.
  \end{displaymath}
\end{thm}
\begin{proof}
  \Cref{lem:exact-inputs} establishes the cohomology of every input complex, while
  \cref{prop:inj/surj} verifies the required compatibility properties of the linking maps.
  The abstract cohomology bound in \cite[Theorem 6]{Arnold2021} therefore gives vanishing
  cohomology in positive degrees. The equality in degree \(0\) follows from
  \cref{lem:zeroth-cohomology}.
\end{proof}

\section{Numerical Results}\label{sec:numerics}

In order to validate the theoretical results of the preceding sections, we conduct a series
of numerical tests pertaining to BGG complexes. These vary in complexity, and each serves a
different purpose:
The first demonstrates the importance of preserving the cohomology of continuous complexes
by comparing admissible and inadmissible refinements.
The second expands on the first, by running the same problem in an adaptive refinement
scheme.
The final example validates a mixed linear elasticity discretization on a standard fracture
mechanics benchmark.

Some implementation details are common to every test, so we present them here:
\begin{itemize}
  \item Every test was implemented in the software package
    \emph{Mantis.jl} \cite{C.Cabanas2026-1}.
  \item The quadrature rule used in every integral is Gauss--Legendre, with \((p_1 +
    1)\times (p_2 + 1)\) points.
  \item All B-spline spaces are maximally smooth and defined over uniform knot-vectors,
    with the polynomial degree of each space dictated by \(\bv{p}\) and the complex in
    question, in the sense of \eqref{eq:hbbgg}.
  \item The mesh refinement between each consecutive level is dyadic, for every dimension.
  \item The mixed formulations used in the following sections are defined as in
    \cite[Section 3.2]{Arnold2010}, but presented in terms of vector proxies.
  \item In each mixed formulation, we will denote the used function spaces as
    \(\funcspace{V}\) and \(\funcspace{W}\), with possible subscripts for boundary
    conditions. We will also write DoFs \(\coloneqq \dim \funcspace{V} + \dim
    \funcspace{W}\).
\end{itemize}

\subsection{Spurious Harmonics}\label{subsec:1-form-hl}

Using the Hessian complex defined in \eqref{eq:2d-elasticity-complex}, we showcase how a
given refinement pattern might lead to spurious harmonics that ruin the overall accuracy of
approximations. For this test, we set \(\bv{p} = (5, 5)\).

Let \(\domain \coloneqq (0,1)^2 \subset \RR^2\), and consider the problem associated with
the middle space of \eqref{eq:2d-elasticity-complex}, for which the discrete mixed weak form
reads:

Find \((\phi, \bv{\sigma}) \in \funcspace{V} \times \funcspace{W}\) such that
\begin{alignat}{2}
  \langle \varphi, \phi \rangle - \langle\nabla \nabla \varphi, \bv{\sigma}\rangle & =
  0,                                                                               &   &
  \forall \varphi \in \funcspace{V},  \notag \\
  \langle\bv{\tau},  \nabla \nabla \phi \rangle + \langle \nabla \times \bv{\tau}, \nabla
  \times \bv{\sigma} \rangle                                                   & =
  \langle \bv{\tau}, \bv{f} \rangle,\qquad                                         &   &
  \forall \bv{\tau} \in \funcspace{W}, \label{eq:2d-elasticity-mwf}
\end{alignat}
where \(\funcspace{V}\coloneqq \hbspace^{\bv{p}}\), \(\funcspace{W}\coloneqq \bv{\Sigma}\),
and \(\bv{f}\) is the forcing term
\[
  \bv{f}(x_1, x_2)\coloneqq
  \begin{bmatrix}
    10                          & \sin(\pi x_1) \sin(\pi x_2) \\
    \sin(\pi x_1) \sin(\pi x_2) & -10
  \end{bmatrix}.
\]
We choose to omit boundary integrals, thereby weakly imposing homogeneous natural boundary
conditions, as these are not required to demonstrate spurious harmonics.

\begin{figure}[!ht]
  \centering
  \def\biwidth{0.3\textwidth}
  \hfill
  \begin{subfigure}[t]{\biwidth}
    \centering
    \begin{tikzpicture}
      \begin{axis}[
          enlargelimits=false,
          height=\textwidth,
          xtick=\empty,
          ytick=\empty,
          x=\textwidth, y=\textwidth,
          hide axis,
          colorbar, colorbar/width=0.2cm,
          point meta min=0,
          point meta max=1,
          colormap/jet,
          colorbar style={
            height=\pgfkeysvalueof{/pgfplots/parent axis height},
            at={(1.05,0.5)}, anchor=west,
            ytick={0, 1},
            yticklabels={
              \(\pgfmathprintnumber[sci]{-5.1e-3}\),
              \(\pgfmathprintnumber[sci]{1.7e-2}\)
            },
            scaled y ticks=false,
          },
        ]
        \addplot graphics [
          xmin=0, xmax=1,
          ymin=0, ymax=1,
        ] {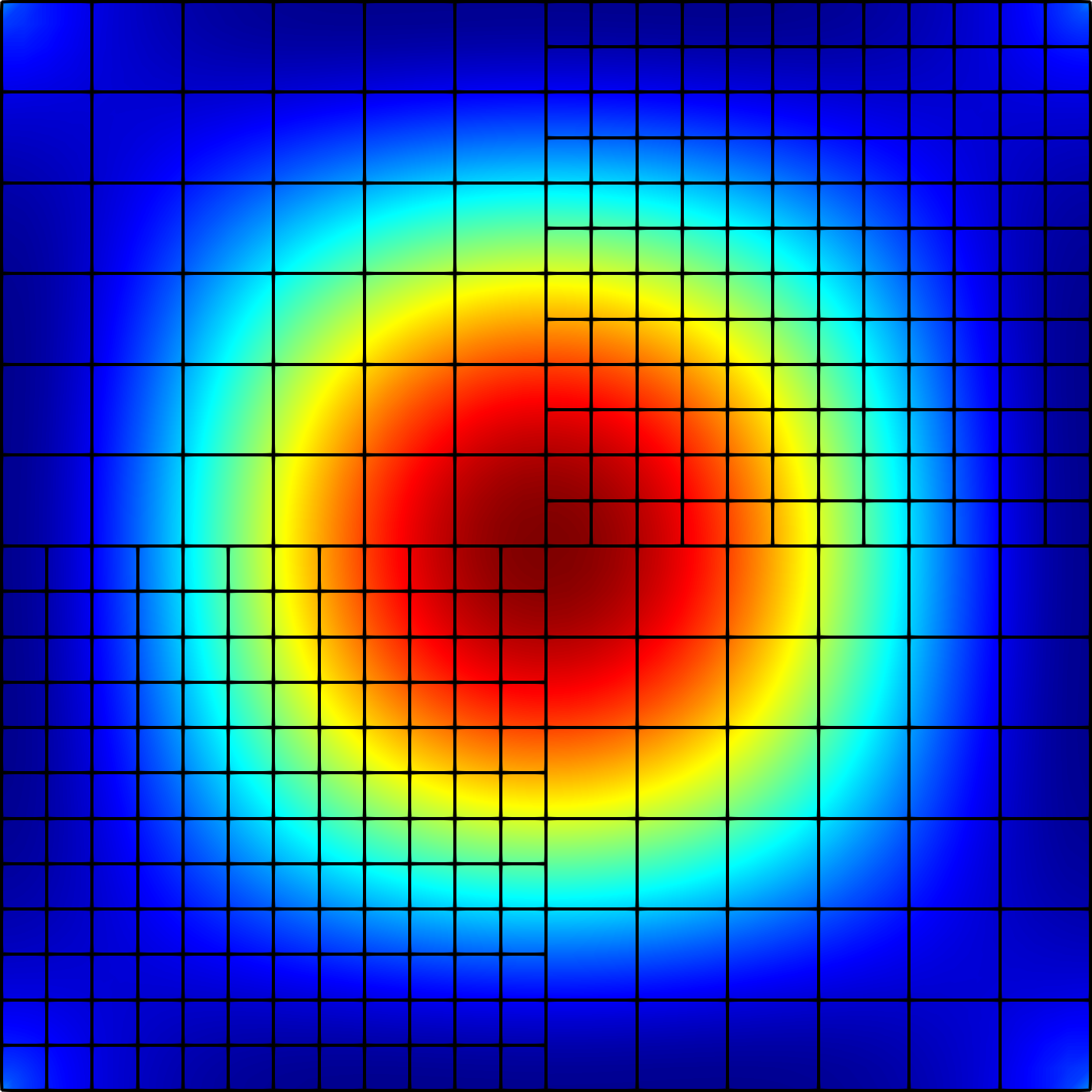};
      \end{axis}
    \end{tikzpicture}
    \caption{Correct approximation on a mesh refined using \((\bv{p}+\bv{1})\)-boxes.}
    \label{fig:1-form-correct}
  \end{subfigure}
  \hfill
  \hspace{5em}
  \begin{subfigure}[t]{\biwidth}
    \centering
    \begin{tikzpicture}
      \begin{axis}[
          enlargelimits=false,
          height=\textwidth,
          xtick=\empty,
          ytick=\empty,
          x=\textwidth, y=\textwidth,
          hide axis,
          colorbar, colorbar/width=0.2cm,
          point meta min=0,
          point meta max=1,
          colormap/jet,
          colorbar style={
            height=\pgfkeysvalueof{/pgfplots/parent axis height},
            at={(1.05,0.5)}, anchor=west,
            ytick={0, 1},
            yticklabels={
              \(\pgfmathprintnumber[sci]{-5.9e2}\),
              \(\pgfmathprintnumber[sci]{5.5e2}\)
            },
            scaled y ticks=false,
          },
        ]
        \addplot graphics [
          xmin=0, xmax=1,
          ymin=0, ymax=1,
        ] {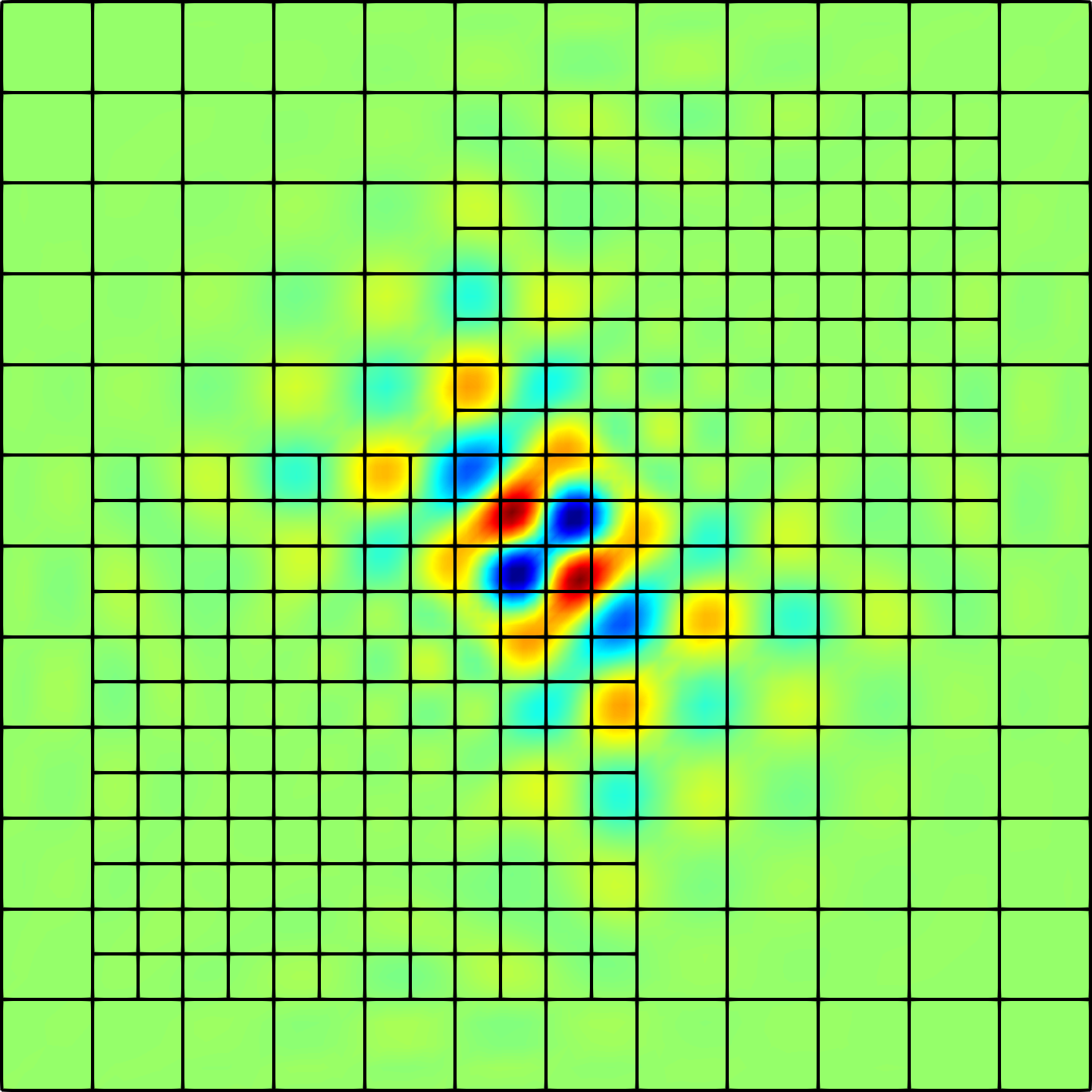};
      \end{axis}
    \end{tikzpicture}
    \caption{
      Spurious approximation on a mesh refined without using \((\bv{p}+\bv{1})\)-boxes.
    }
    \label{fig:1-form-spurious}
  \end{subfigure}
  \hfill\strut
  \vskip\baselineskip
  \hfill
  \begin{subfigure}[t]{\biwidth}
    \centering
    \begin{tikzpicture}
      \begin{axis}[
          enlargelimits=false,
          height=\textwidth,
          xtick=\empty,
          ytick=\empty,
          x=\textwidth, y=\textwidth,
          hide axis,
          colorbar, colorbar/width=0.2cm,
          point meta min=0,
          point meta max=1,
          colormap/jet,
          colorbar style={
            height=\pgfkeysvalueof{/pgfplots/parent axis height},
            at={(1.05,0.5)}, anchor=west,
            ytick={0, 1},
            yticklabels={
              \(\pgfmathprintnumber[sci]{-5.7e-3}\),
              \(\pgfmathprintnumber[sci]{6.4e-3}\)
            },
            scaled y ticks=false,
          },
        ]
        \addplot graphics [
          xmin=0, xmax=1,
          ymin=0, ymax=1,
        ] {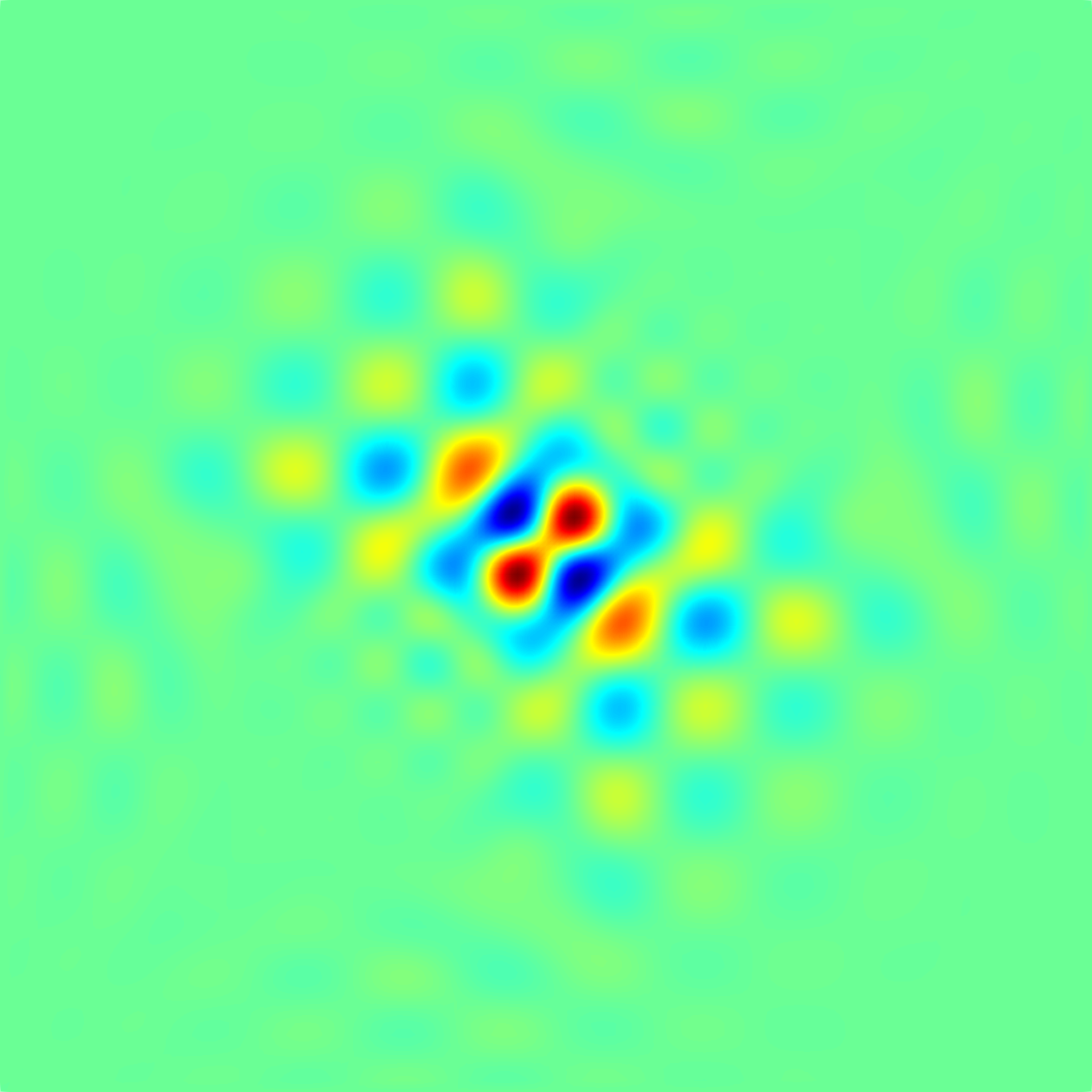};
      \end{axis}
    \end{tikzpicture}
    \caption{First spurious harmonic field.}
    \label{fig:harmonic-1}
  \end{subfigure}
  \hfill
  \hspace{5em}
  \begin{subfigure}[t]{\biwidth}
    \centering
    \begin{tikzpicture}
      \begin{axis}[
          enlargelimits=false,
          height=\textwidth,
          xtick=\empty,
          ytick=\empty,
          x=\textwidth, y=\textwidth,
          hide axis,
          colorbar, colorbar/width=0.2cm,
          point meta min=0,
          point meta max=1,
          colormap/jet,
          colorbar style={
            height=\pgfkeysvalueof{/pgfplots/parent axis height},
            at={(1.05,0.5)}, anchor=west,
            ytick={0, 1},
            yticklabels={
              \(\pgfmathprintnumber[sci]{-6.4e-3}\),
              \(\pgfmathprintnumber[sci]{6.2e-3}\)
            },
            scaled y ticks=false,
          },
        ]
        \addplot graphics [
          xmin=0, xmax=1,
          ymin=0, ymax=1,
        ] {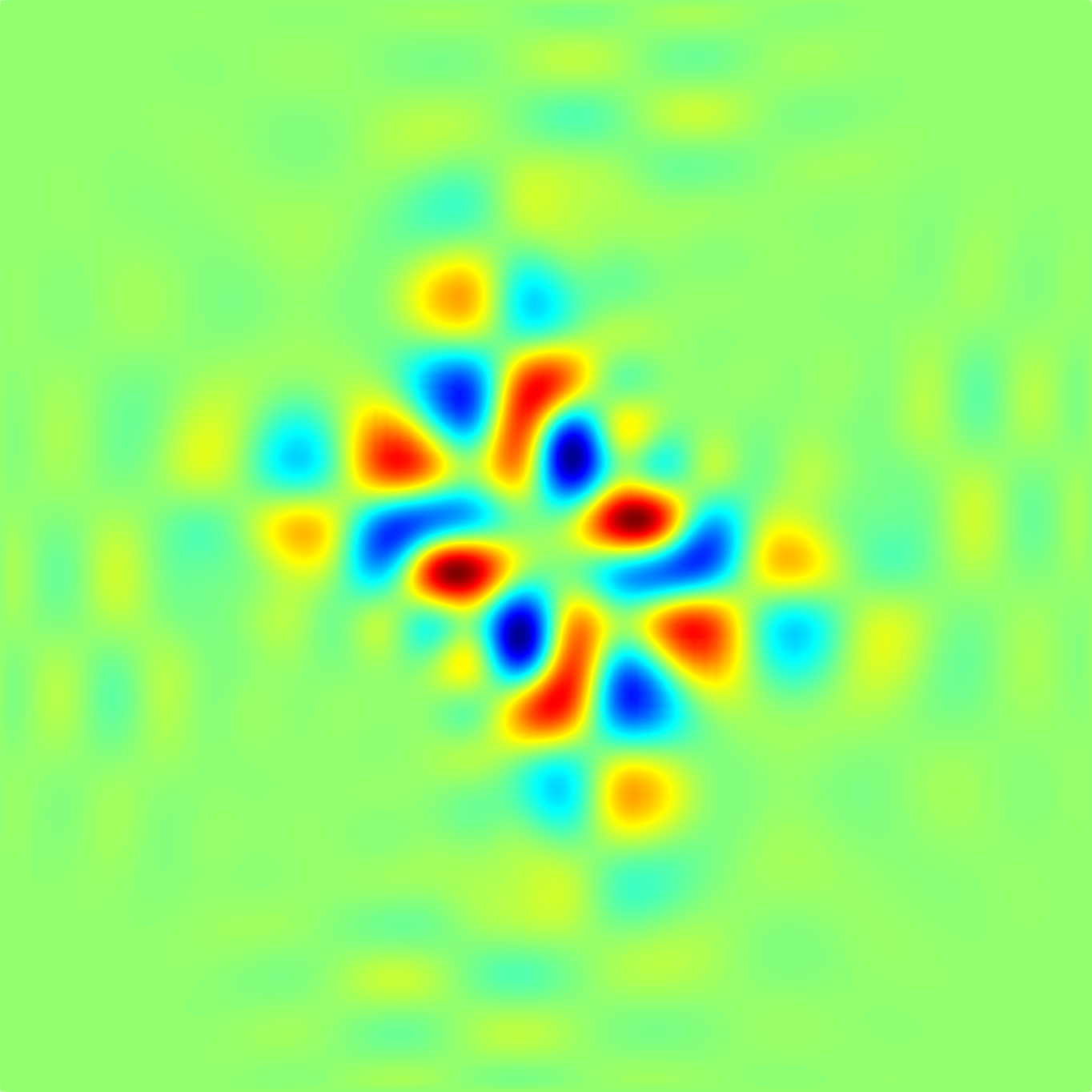};
      \end{axis}
    \end{tikzpicture}
    \caption{Second spurious harmonic field.}
    \label{fig:harmonic-2}
  \end{subfigure}
  \hfill\strut
  \caption{
    Top: components \(\sigma_{12}\) of the two solutions to \eqref{eq:2d-elasticity-mwf}.
    The left solution is computed on a mesh that leads to a discrete complex
    cohomologically equivalent to the continuous one, while the mesh on the right does
    not.
    Bottom: \((1,2)\)-components of two linearly independent spurious discrete harmonic
    fields in \(\funcspace{W}\), arising from the refinement in \cref{fig:1-form-spurious}.
  }
  \label{fig:2d-elasticity-example}
\end{figure}

A comparison between two approximations is presented in \cref{fig:2d-elasticity-example}.
Each approximation will use a different locally refined mesh, obtained from the same
starting \(12\times12\) tensor-product mesh.
For the first approximation, we refine the bottom-left and top-right
\((\bv{p}+\bv{1})\)-boxes associated with the coarse mesh; see \cref{fig:1-form-correct}.
For the second, we do not use \((\bv{p}+\bv{1})\)-boxes, to show spurious results, and
instead refine the region depicted in \cref{fig:1-form-spurious}.
This region is chosen such that the first row of \eqref{eq:twodbgg} satisfies all the
sufficient conditions to ensure a correct discrete cohomology, but the second row breaks
\cite[Assumption 3(a)]{Shepherd2024}.

As expected, a cohomology-breaking refinement completely ruins the quantitative and
qualitative value of the approximation.
The lack of cohomology preservation can also be verified numerically. System
\eqref{eq:2d-elasticity-mwf} can be rewritten as: Find vectors \(\bv{c}_{\phi},
\bv{c}_{\bv{\sigma}}\), such that
\begin{equation}\label{eq:mixed-blocks}
  \begin{pmatrix}
    A & -B^T \\
    B & C
  \end{pmatrix}
  \begin{pmatrix}
    \bv{c}_{\phi} \\
    \bv{c}_{\bv{\sigma}}
  \end{pmatrix}
  =
  \begin{pmatrix}
    0 \\
    F
  \end{pmatrix},
\end{equation}
where \(A,B, C, F\) correspond to the inner products in \eqref{eq:2d-elasticity-mwf}, and
\(\bv{c}_{\phi}, \bv{c}_{\bv{\sigma}}\) to the coefficients determining \(\phi\) and
\(\bv{\sigma}\).
Since \(\domain\) is contractible, the continuous first cohomology vanishes.
A cohomology-preserving discretization should reproduce this at the discrete level.
However, in the spurious case, we witness
\[
  \dim \cohomo^1 = \dim \funcspace{W} - \rank B - \rank C = 1128 - 382 - 744 = 2,
\]
whereas the admissible case does indeed satisfy \(\dim \cohomo^1 = 0\).
As predicted by \cref{thm:exact-bgg}, admissible refinement preserves the
trivial first cohomology, whereas arbitrary refinement can introduce spurious harmonic
fields.

\subsection{Adaptive Refinement}\label{subsec:adaptive}

The next problem depicts the convergence rates of locally refined spaces arising from a BGG
complex. The complex and weak formulation are the same as in \cref{subsec:1-form-hl}, but we
change the forcing term to get a more meaningful refinement pattern.
In particular, the forcing term \(\bv{f}\) is chosen such that the analytical solution
\(\bv{\sigma}_{\text{ex}}\) is equal to:
\begin{equation}
  \bv{\sigma}_{\text{ex}}(x_1, x_2) =
  b(x_1,x_2)\tanh(20(x_1^2 + x_2^2 - 1))
  \begin{pmatrix}
    \frac{1}{3} & \frac{1}{4}\\
    \frac{1}{4} & 1
  \end{pmatrix},
  \label{eq:adaptive-sol}
\end{equation}
where \(b(x_1,x_2)\coloneqq \sin(\pi x_1)^3\sin(\pi x_2)^3\).

\begin{figure}[!ht]
  \centering
  \def\biwidth{0.3\textwidth}
  \begin{subfigure}[t]{\biwidth}
    \centering
    \begin{tikzpicture}
      \begin{axis}[
          enlargelimits=false,
          height=\textwidth,
          xtick=\empty,
          ytick=\empty,
          x=\textwidth, y=\textwidth,
          hide axis,
          colorbar, colorbar/width=0.2cm,
          point meta min=0, point meta max=1,
          colormap/jet,
          colorbar style={
            height=\pgfkeysvalueof{/pgfplots/parent axis height},
            at={(1.05,0.5)}, anchor=west,
            ytick={0, 1},
            yticklabels={
              \(\pgfmathprintnumber[sci]{-6.1e-5}\),
              \(\pgfmathprintnumber[sci]{1.4e-5}\)
            },
            scaled y ticks=false,
          },
        ]
        \addplot graphics [
          xmin=0, xmax=1,
          ymin=0, ymax=1,
        ] {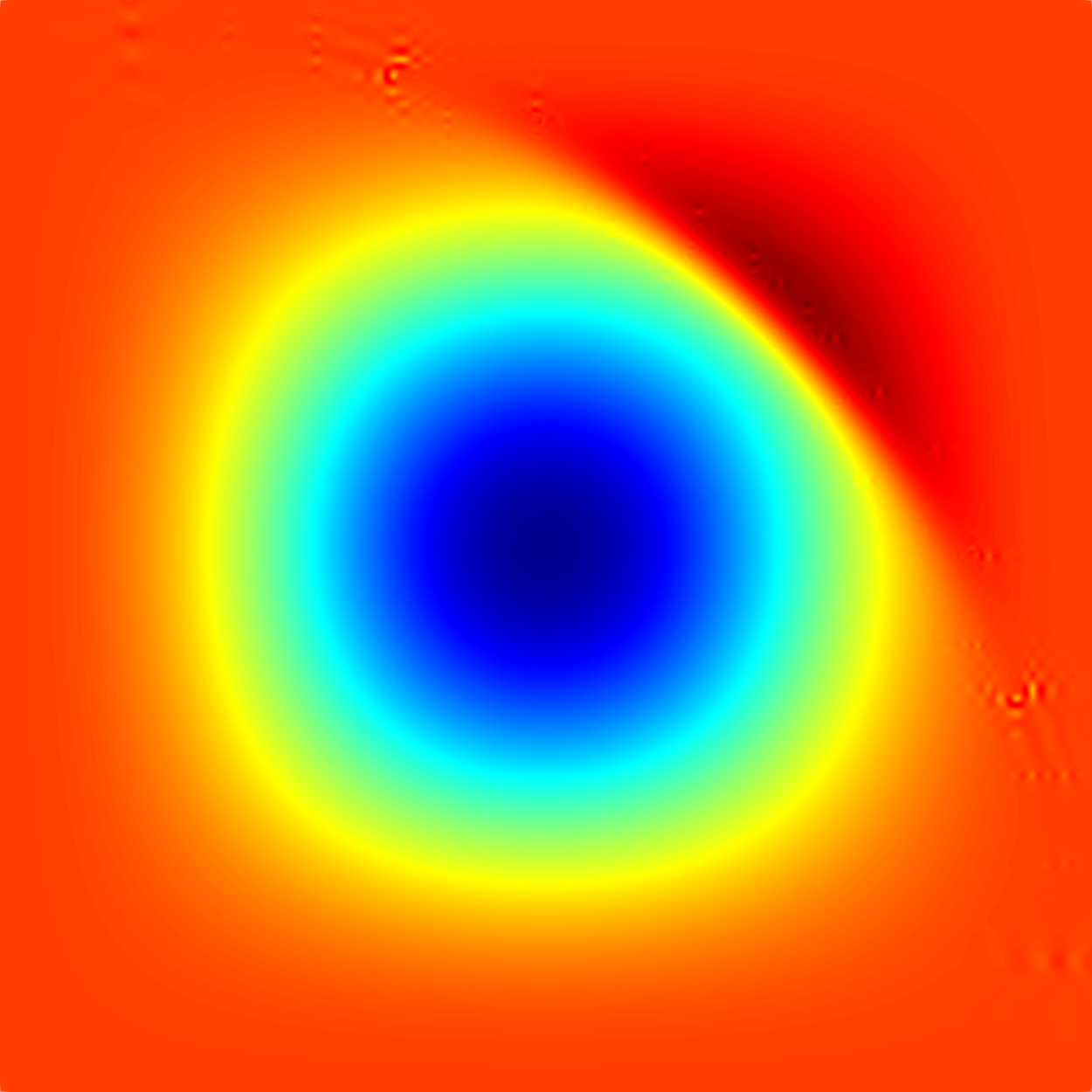};
      \end{axis}
    \end{tikzpicture}
    \caption{Component \(\sigma_{12}\).}
    \label{fig:gradrot-example-sol}
  \end{subfigure}
  \hfill
  \begin{subfigure}[t]{\biwidth}
    \centering
    \includegraphics[width=\textwidth]{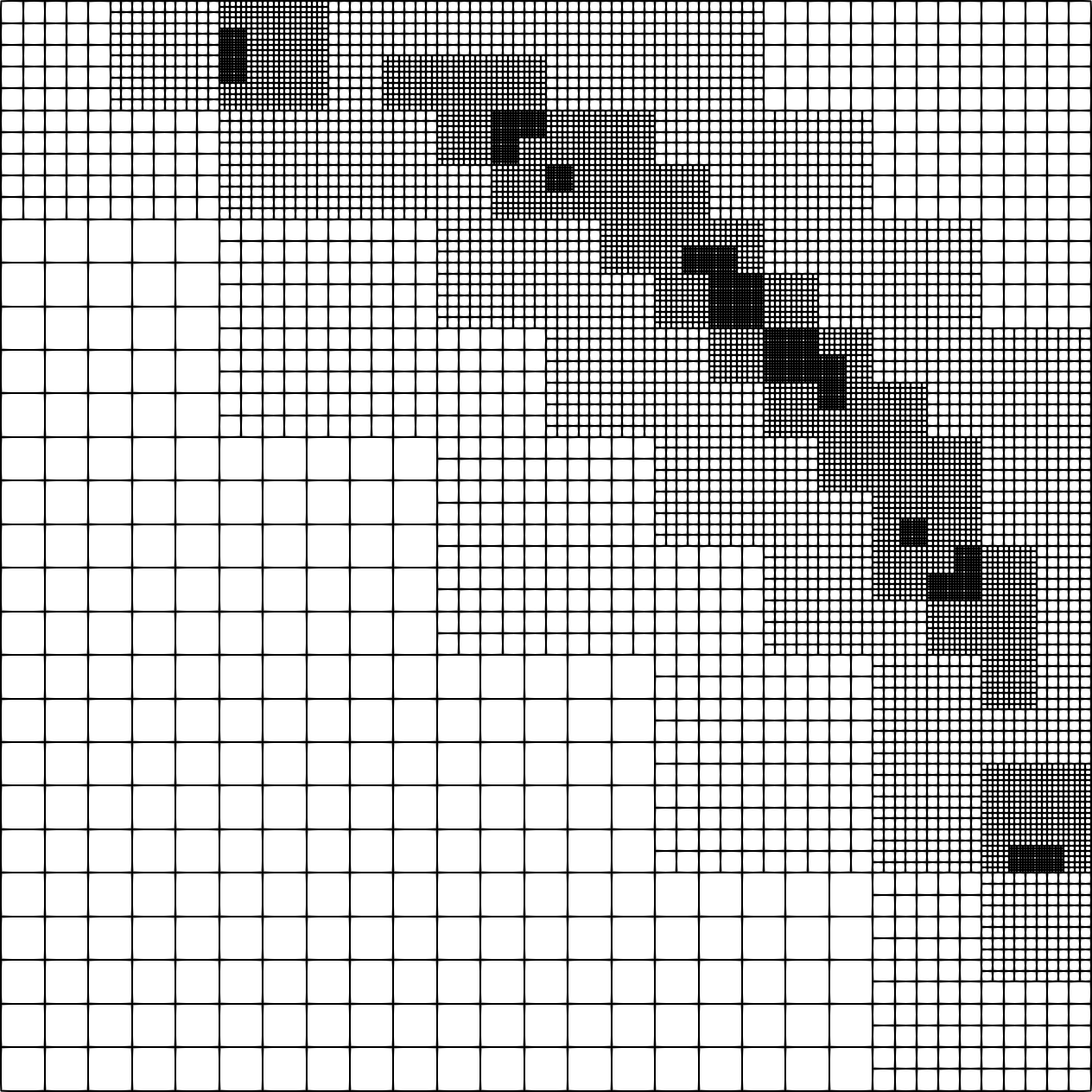}
    \caption{Locally refined mesh.}
    \label{fig:gradrot-example-mesh}
  \end{subfigure}
  \caption{
    Example solution \(\bv{\sigma}\) of \eqref{eq:2d-elasticity-mwf}, for \(\bv{p}=(4,4),
    S=5, \theta=0.9\). \Cref{fig:gradrot-example-sol} shows component \(\sigma_{12}\) of the
    computed solution \(\bv{\sigma}\), and
    \cref{fig:gradrot-example-mesh} depicts the locally refined mesh at the last step of the
    adaptive algorithm.
  }
  \label{fig:gradrot-example}
\end{figure}

In order to test a natural use-case of local refinement, we implement an adaptive refinement
scheme. The problem is solved for various polynomial degrees \(\bv{p}\), and the initial
mesh is a uniform Cartesian mesh composed of \(5\times5\) \qbox{(\bv{p}+\bv{1})}es.
To define the adaptive loop, we use \(S\) and \(\theta\), denoting the
number of adaptive steps and a refinement parameter, respectively.
The loop is summarized in the following list:
\begin{enumerate}
  \item Solve problem \eqref{eq:2d-elasticity-mwf}.
  \item Compute the element-wise errors
    \(\|\bv{\sigma}-\bv{\sigma}_{\text{ex}}\|_{L^2(\meshel)}\), for every element
    \(\meshel\),
    using the exact solution \eqref{eq:adaptive-sol}.
  \item Select the elements satisfying
    \(\|\bv{\sigma}-\bv{\sigma}_{\text{ex}}\|_{L^2(\meshel)}\geq(1-\theta)E_{\text{max}}\),
    where \(E_{\text{max}}\) is the maximum error from step 2.
  \item Select all the \qbox{(\bv{p}+\bv{1})}es containing elements from step 3.
  \item Mark all the elements in the \qbox{(\bv{p}+\bv{1})}es from step 4 for refinement.
  \item Refine \(\funcspace{V}\) and \(\funcspace{W}\).
  \item Return to step 1 if the adaptive step is less than \(S\); otherwise stop.
\end{enumerate}
An example component of \(\bv{\sigma}\) and the corresponding mesh are shown in
\cref{fig:gradrot-example}.

\begin{figure}[!ht]
  \centering
  \begin{tikzpicture}
    \begin{loglogaxis}[
        width=\textwidth,
        height=0.4\textheight,
        xlabel={\(\left(\text{DoFs}\right)^{-1/2}\)},
        ylabel={\(\| \bv{\sigma} - \bv{\sigma}_{\text{ex}}\|_{L^2(\domain;
        \mathbb{S})}\)},
        grid=both,
        grid style={line width=0.2pt, draw=gray!20},
        major grid style={line width=0.4pt, draw=gray!60},
        legend pos=south east,
        legend cell align=right,
        mark size=2pt,
      ]

      \addplot[
        color=black,
        mark=x,
        thick,
      ] table[
        x expr=1/sqrt(\thisrow{dofs}),
        y=error,
        col sep=comma,
      ] {figures/adaptive-p2.csv};
      \addlegendentry{\(\bv{p}=(2,2)\), H}

      \addplot[
        color=black,
        mark=triangle*,
        thick,
      ] table[
        x expr=1/sqrt(\thisrow{dofs}),
        y=error,
        col sep=comma,
      ] {figures/adaptive-p3.csv};
      \addlegendentry{\(\bv{p}=(3,3)\), H}

      \addplot[
        color=black,
        mark=square*,
        thick,
      ] table[
        x expr=1/sqrt(\thisrow{dofs}),
        y=error,
        col sep=comma,
      ] {figures/adaptive-p4.csv};
      \addlegendentry{\(\bv{p}=(4,4)\), H}

      \addplot[
        color=black,
        mark=pentagon*,
        thick,
      ] table[
        x expr=1/sqrt(\thisrow{dofs}),
        y=error,
        col sep=comma,
      ] {figures/adaptive-p5.csv};
      \addlegendentry{\(\bv{p}=(5,5)\), H}

      \addplot[
        color=black,
        mark=+,
        thick,
        dashed,
        mark options={solid},
      ] table[
        x expr=1/sqrt(\thisrow{dofs}),
        y=error,
        col sep=comma,
      ] {figures/tensor-p2.csv};
      \addlegendentry{\(\bv{p}=(2,2)\), T}
      \logLogSlopeTriangle{0.30}{0.05}{0.63}{1}{black};

      \addplot[
        color=black,
        mark=triangle,
        thick,
        dashed,
        mark options={solid},
      ] table[
        x expr=1/sqrt(\thisrow{dofs}),
        y=error,
        col sep=comma,
      ] {figures/tensor-p3.csv};
      \addlegendentry{\(\bv{p}=(3,3)\), T}
      \logLogSlopeTriangle{0.2}{0.05}{0.27}{2}{black};

      \addplot[
        color=black,
        mark=square,
        thick,
        dashed,
        mark options={solid},
      ] table[
        x expr=1/sqrt(\thisrow{dofs}),
        y=error,
        col sep=comma,
      ] {figures/tensor-p4.csv};
      \addlegendentry{\(\bv{p}=(4,4)\), T}
      \logLogSlopeTriangle{0.37}{0.05}{0.32}{3}{black};

      \addplot[
        color=black,
        mark=pentagon,
        thick,
        dashed,
        mark options={solid},
      ] table[
        x expr=1/sqrt(\thisrow{dofs}),
        y=error,
        col sep=comma,
      ] {figures/tensor-p5.csv};
      \addlegendentry{\(\bv{p}=(5,5)\), T}
      \logLogSlopeTriangle{0.5}{0.05}{0.48}{4}{black};

    \end{loglogaxis}
  \end{tikzpicture}
  \caption{
    Convergence results of the adaptive refinement scheme applied to
    \eqref{eq:2d-elasticity-mwf}.
    A global refinement strategy is also shown for comparison.
    The adaptive case is indicated by H and the global refinement by T.
  }
  \label{fig:adaptive-convergence}
\end{figure}
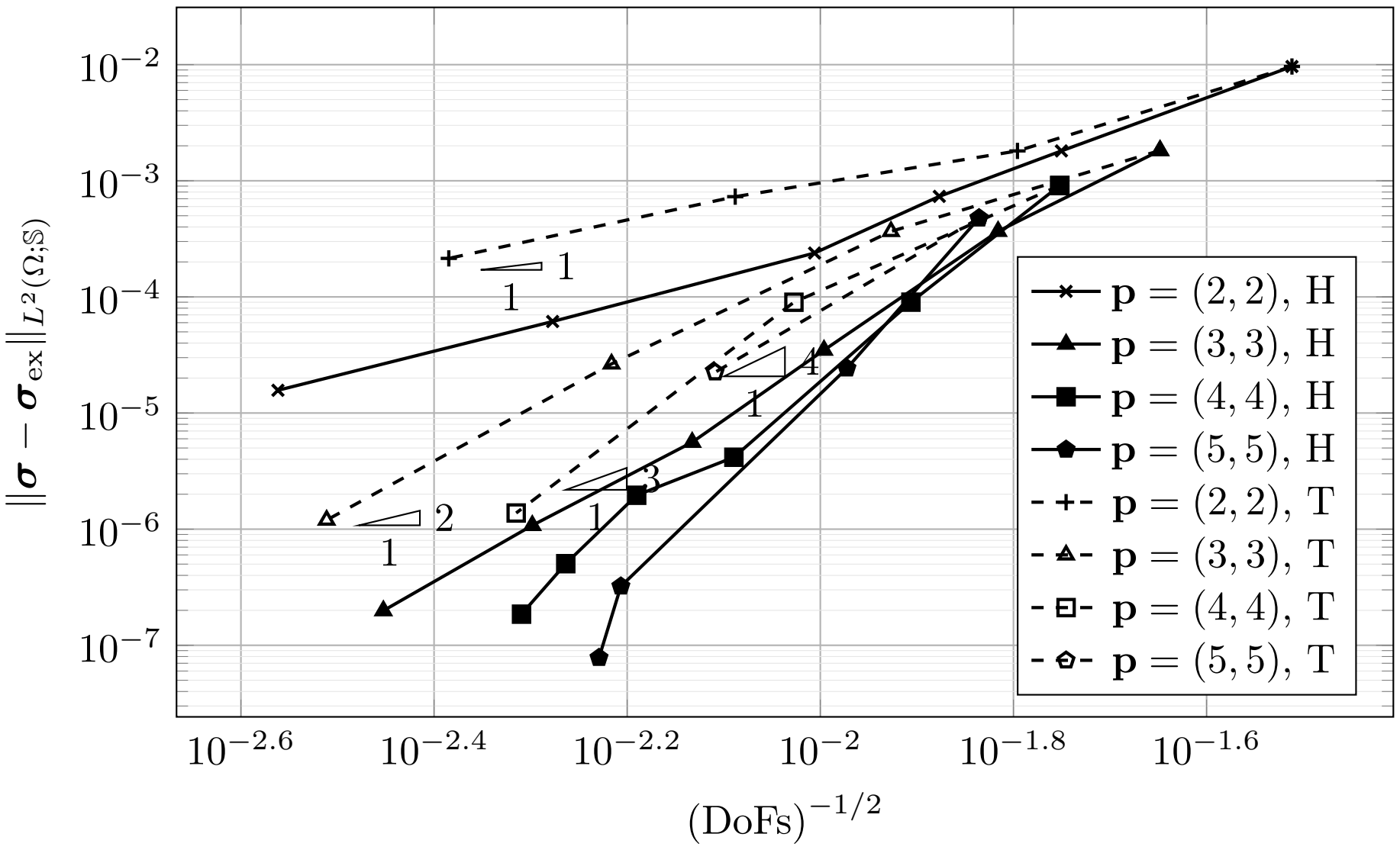

In \cref{fig:adaptive-convergence}, we exhibit the convergence rates of the adaptive scheme,
for different choices of polynomial degree \(\bv{p}\) and \(S\), with fixed \(\theta=0.9\).
We compare the rates against a global refinement procedure.
Overall, the locally refined spaces offer better approximations for the same number of
degrees of freedom.
Even though the exact solution is smooth in \(\domain\), it has a localized sharp gradient,
which justifies the better convergence rates of hierarchical B-splines.
It is likely that the results are even more pronounced for non-smooth solutions; for
instance, with singularities.
We note that the super-convergent behavior for \(\bv{p}=(3,3)\) and \(\bv{p}=(4,4)\) in
the global refinement procedure is likely pre-asymptotic behavior.
Despite that, we observe that local refinement is still a valuable alternative that can
yield the same error with fewer degrees of freedom.
Furthermore, as predicted by \cref{thm:exact-bgg}, a refinement scheme based on
\qbox{(\bv{p}+\bv{1})}es produces no spurious results.

\subsection{Elasticity Benchmark}

To fully leverage the advantages of local refinement, our final test shows a problem
where singular stress is observed at a single point. The benchmark in question is the Single
Edge Notched Tension (SENT) test \cite{ZambranoCarrillo2024}. This benchmark is particularly
suitable because the stress singularity at the crack tip benefits from local refinement
while simultaneously testing the stability of the mixed formulation.
We start by defining
the relevant complex: a rotated version of \eqref{eq:2d-elasticity-complex} obtained from a
\(\frac{\pi}{2}\) rotation of two-dimensional vector fields. The construction is altogether
similar to what is presented in \cref{subsec:2d-example}, so we provide only the final
result:
\begin{equation}\label{eq:2d-rot-elasticity-complex}
  \rotelasticitycomplex{\hbspace},
\end{equation}
where
\begin{equation*}
  \funcspace{W} \coloneqq
  \begin{pmatrix}
    \hbspace^{\bv{p}-(0,2)} & \hbspace^{\bv{p}-(1,1)} \\
    \hbspace^{\bv{p}-(1,1)} & \hbspace^{\bv{p}-(2,0)}
  \end{pmatrix}
  \cap \mathbb{S}^{2\times2}, \quad
  \funcspace{V} \coloneqq
  \begin{pmatrix}
    \hbspace^{\bv{p}-(1,2)} \\
    \hbspace^{\bv{p}-(2,1)}
  \end{pmatrix}.
\end{equation*}
The problem associated with the last space of \eqref{eq:2d-rot-elasticity-complex} yields
the standard Hellinger--Reissner formulation of linear elasticity.

\begin{figure}[ht]
  \begin{center}
    \def\W{0.05}
    \def\H{0.2}
    \begin{tikzpicture}[scale=20]
      \begin{scope}[local bounding box = full]
        \draw [fill=black!20] (-\W/2, -\H/2) rectangle (\W/2, \H/2);
        \draw [thick] (-\W/2, 0) -- (0, 0);
        \node[below] at (0, -\H/2) {\(W\)};
        \node[right] at (\W/2, 0) {\(H\)};
        \node[left] at (-\W/2, 0) {Notch};
      \end{scope}
      \begin{scope}[local bounding box = half, shift={(full.base east)}, xshift=0.1cm]
        \draw [dashed, black!20] (-\W/2, -\H/2) rectangle (\W/2, 0);
        \draw [fill=black!20] (-\W/2, 0) rectangle (\W/2, \H/2);
        \tikzset{
          roller/.pic={
            \draw [fill=white] (-2, 0) circle (1);
            \draw [fill=white] (0, 0) circle (1);
            \draw [fill=white] (2, 0) circle (1);
            \draw [fill=white] (-3, 1) -- (3, 1) -- (0, 6) -- cycle;
          }
        }
        \foreach \x in {0, \W/4, \W/2} {
          \pic[scale=0.04] at (\x, -0.014) {roller};
        }
        \foreach \x in {-\W/2, -\W/4, 0, \W/4, \W/2} {
          \draw [-Latex] (\x, \H/2) -- (\x, 1.2*\H/2);
        }
        \node[right] at (\W/2, \H/2+0.01) {\(\bv{T}\)};
        \node[below] at (0, -\H/2) {\(W\)};
        \node[right] at (\W/2, \H/4) {\(H/2\)};
      \end{scope}
      \begin{scope}[local bounding box = bc, shift={(half.base east)}, xshift=0.08cm]
        \draw [dashed, black!20] (-\W/2, -\H/2) rectangle (\W/2, 0);
        \draw [fill=black!20] (-\W/2, 0) rectangle (\W/2, \H/2);
        \node[above] at (0, \H/2) {\(\Gamma_{T}\)};
        \node[below] at (1/3*\W, 0) {\(\Gamma_{C}\)};
        \draw (0,-0.005) -- (0, 0.005);
        \node[below] at (-1/4*\W, 0) {\(\Gamma_{F}\)};
        \node[left] at (-\W/2, \H/4) {\(\Gamma_{F}\)};
        \node[right] at (\W/2, \H/4) {\(\Gamma_{F}\)};
      \end{scope}
      \draw [->, shorten >=5pt] (full.east) -- (full.east -| half.west);
    \end{tikzpicture}
  \end{center}
  \caption{
    Schematic representation of the boundary conditions for the single notch
    numerical test.
  }
  \label{fig:notch-bc}
\end{figure}
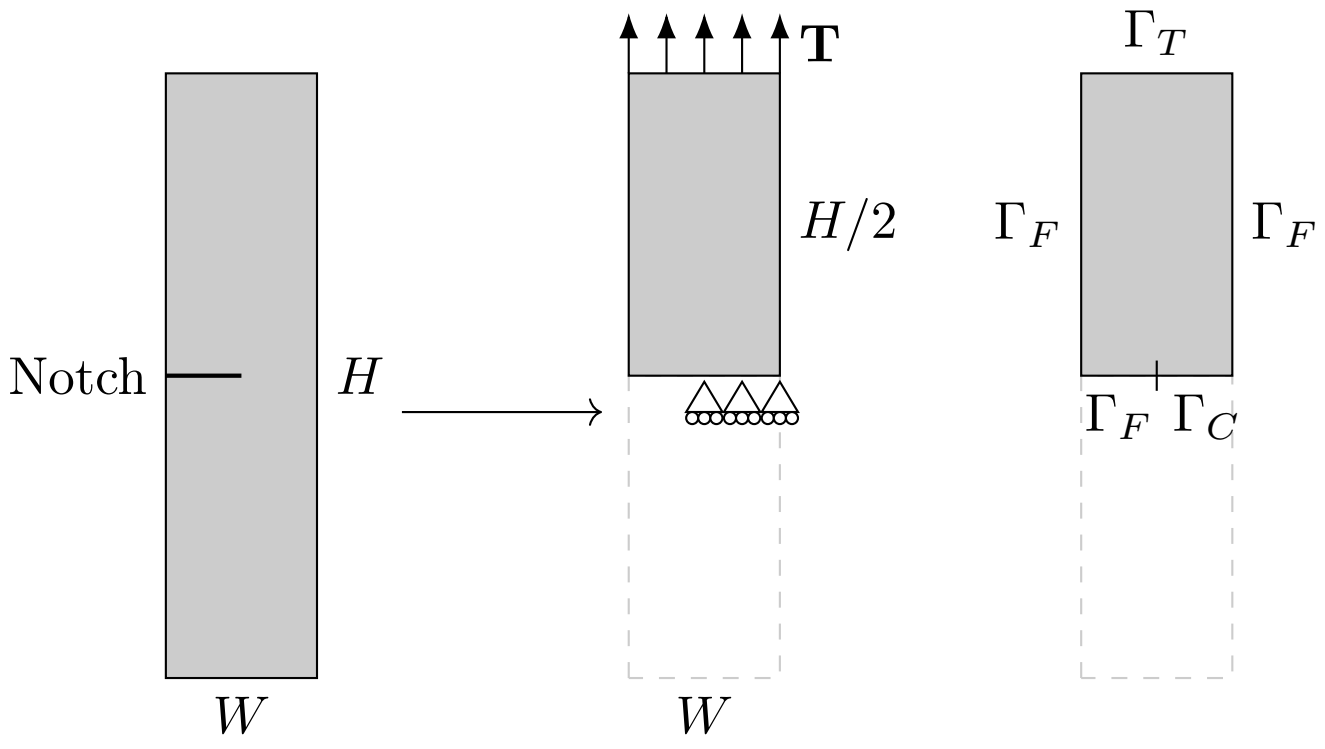

The domain of interest for this problem is \(\domain \coloneqq (-\frac{W}{2} , \frac{W}{2})
\times (-\frac{H}{2}, \frac{H}{2}) \subset \RR^2\), with \(W=\qty{0.05}{\meter}\) and
\(H=\qty{0.2}{\meter}\). The intention is to simulate a vertically centered crack by
exploiting the symmetry of the problem, and imposing certain boundary conditions.
The computational domain is therefore reduced to \((-\frac{W}{2} , \frac{W}{2}) \times (0,
\frac{H}{2})\).
For boundary conditions, we apply a uniform normal traction \(\bv{T}\) at the top boundary,
\(\Gamma_{T}\), of the domain. On the right half of the bottom boundary,
\(\Gamma_C\),
we impose the symmetry conditions \(u_2=0\) and \(\sigma_{12}=0\).
The zero tangential traction is incorporated into the stress space, while the
zero normal displacement is imposed naturally through the first variational equation.
To prevent the remaining horizontal rigid body motions, we enforce
\(\int_{\domain}u_1d\domain=0\) via a scalar Lagrange multiplier.
Finally, all other parts of the boundary, \(\Gamma_{F}\), have free displacement, so we
impose zero traction.
As such, \(\partial\domain\eqqcolon \Gamma = \Gamma_{T} \cup \Gamma_{C} \cup \Gamma_{F}\).
A schematic representation can be seen in \cref{fig:notch-bc}.

Since this benchmark requires non-homogeneous traction boundary conditions, we modify the
trial and test stress spaces accordingly, and define
\begin{align*}
  \funcspace{W}_{\bv{T}} &= \{
    \bv{\sigma} \in \funcspace{W}:
    \bv{\sigma}\cdot \bv{n}|_{\Gamma_{T}} = \bv{T}, \quad
    \bv{\sigma}\cdot \bv{n}|_{\Gamma_{F}} = \bv{0}, \quad
    \sigma_{12}|_{\Gamma_{C}} = 0
  \},\\
  \funcspace{W}_{\bv{0}} &= \{
    \bv{\sigma} \in \funcspace{W}:
    \bv{\sigma}\cdot \bv{n}|_{\Gamma_{T}} = \bv{0}, \quad
    \bv{\sigma}\cdot \bv{n}|_{\Gamma_{F}} = \bv{0}, \quad
    \sigma_{12}|_{\Gamma_{C}} = 0
  \},
\end{align*}
where \(\bv{n}\) is the outward unit normal vector of \(\Gamma\).
The resulting weak formulation is then:
Find \((\bv{\sigma}, \bv{u}, \lambda) \in \funcspace{W}_{\bv{T}} \times \funcspace{V}
\times \RR\) such that
\begin{alignat}{2}
  \langle \bv{\tau}, \mathcal{S}(\bv{\sigma}) \rangle
  +
  \langle \nabla \cdot \bv{\tau}, \bv{u} \rangle
  & = 0, &  & \forall \bv{\tau} \in
  \funcspace{W}_{\bv{0}},
  \notag \\
  \langle \bv{v}, \nabla \cdot \bv{\sigma} \rangle
  +
  \langle v_1, \lambda \rangle
  & = 0, \quad &  & \forall \bv{v} \in
  \funcspace{V}, \label{eq:2d-rot-elasticity-mwf}\\
  \langle \theta, u_1 \rangle & = 0, \quad &  & \forall \theta \in \RR,
  \notag
\end{alignat}
where \(\mathcal{S}:\mathbb{S}^{2\times2} \to \mathbb{S}^{2\times2}\) is the compliance
tensor, defined, in Voigt notation, as the inverse of the elasticity tensor
\(\mathcal{C}\) applied to the strain tensor \(\bv{\epsilon}\):
\[
  \mathcal{C}\left(
    \begin{bmatrix}
      \epsilon_{11} \\
      \epsilon_{22} \\
      \gamma_{12}
    \end{bmatrix}
  \right) \coloneqq
  \frac{E}{(1 + \nu)(1 - 2\nu)}
  \begin{bmatrix}
    1 - \nu & \nu & 0 \\
    \nu & 1 - \nu & 0 \\
    0 & 0 & \frac{1-2\nu}{2} \\
  \end{bmatrix}
  \begin{bmatrix}
    \epsilon_{11} \\
    \epsilon_{22} \\
    \gamma_{12}
  \end{bmatrix},
\]
for given Young's modulus \(E\) and Poisson's ratio \(\nu\), with the convention
that \(\gamma_{12} = 2\epsilon_{12}\).
This gives us the usual relations \(\bv{\sigma} = \mathcal{C}(\bv{\epsilon})\) and
\(\bv{\epsilon} = \mathcal{S}(\bv{\sigma})\).

In order to test the accuracy of our implementation, we compute the mode-I stress intensity
factor \(K_h\), and compare it with a known empirical solution \(K\)
\cite{Tada2000}. For our choice of geometry and loading, we have
\[
  K = T \sqrt{\pi \frac{W}{2}} F\left(\frac{1}{2}\right)
\]
and
\[
  F\left(\frac{a}{b}\right) \coloneqq \sqrt{\frac{2b}{\pi a} \tan \frac{\pi
  a}{2b}}\frac{0.752 + 2.02\frac{a}{b} +
  0.37 (1-\sin\frac{\pi a}{2b})^3}{\cos\frac{\pi a}{2b}}.
\]
To compute \(K_h\), we use the plane-strain expression \cite{Irwin1957, RiceJ1968}
\[
  K_h \coloneqq \sqrt{\frac{J E}{1-\nu^2}},
\]
where \(J\) is the energy release rate, defined as the following integral
\cite{RiceJ1968}:
\[
  J \coloneqq \int_{\Gamma_{N}} \left( U \, dx_2 - \bv{\sigma}\bv{n}\cdot
  \frac{\partial\bv{u}}{\partial x_1} \, ds \right),
\]
with \(U \coloneqq \frac{1}{2}\, \bv{\sigma}:\bv{\epsilon}\) being the strain
energy density function and \(\Gamma_{N}\) a contour around the crack tip.
To compute this value numerically, we start by defining \(\Gamma_{N/2}\) as the contour
formed by the outer boundaries of elements located \(\bv{p}+\bv{1}\) elements away from
the notch, only on the top half of the domain. Then, we again exploit the symmetry of the
problem, and set \(J\) as twice the integral over \(\Gamma_{N/2}\).

\begin{figure}[!ht]
  \newlength{\plotheight}
  \setlength{\plotheight}{6cm}

  \def\biwidth{0.25\textwidth}
  \begin{subfigure}[b]{\biwidth}
    \centering
    \begin{tabular}{cc}
      \includegraphics[height=\plotheight]{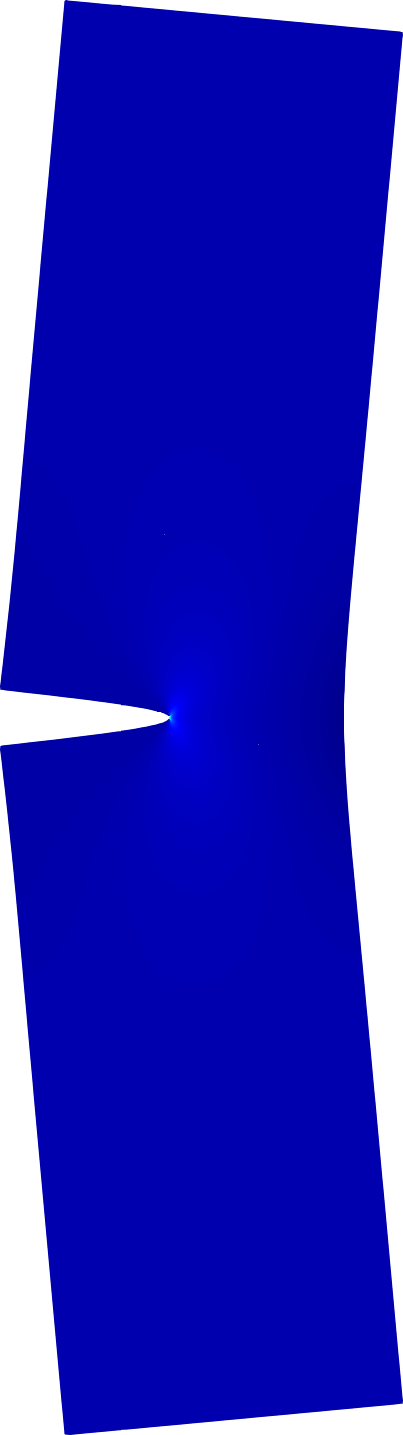} &
      \begin{tikzpicture}
        \begin{axis}[
            enlargelimits=false,
            hide axis,
            scale only axis,
            width=0pt,
            height=0pt,
            colorbar,
            point meta min=0,
            point meta max=1,
            colormap/jet,
            colorbar style={
              width=0.2cm,
              height=0.9\plotheight,
              ytick={0,1},
              scaled y ticks=false,
              yticklabels={
                \pgfmathprintnumber{-0.27},
                \pgfmathprintnumber{11}
              },
              ylabel = {\si{\giga\pascal}},
              ylabel style={
                rotate=-180,
                yshift=-2.5em,
              },
            },
          ]
          \addplot[draw=none] coordinates {(0,0)};
        \end{axis}
      \end{tikzpicture}
    \end{tabular}

    \caption{Stress \(\sigma_{22}\).}
    \label{fig:notch-stress}
  \end{subfigure}
  \hfill
  \begin{subfigure}[b]{\biwidth}
    \centering
    \begin{tabular}{cc}
      \includegraphics[height=\plotheight]{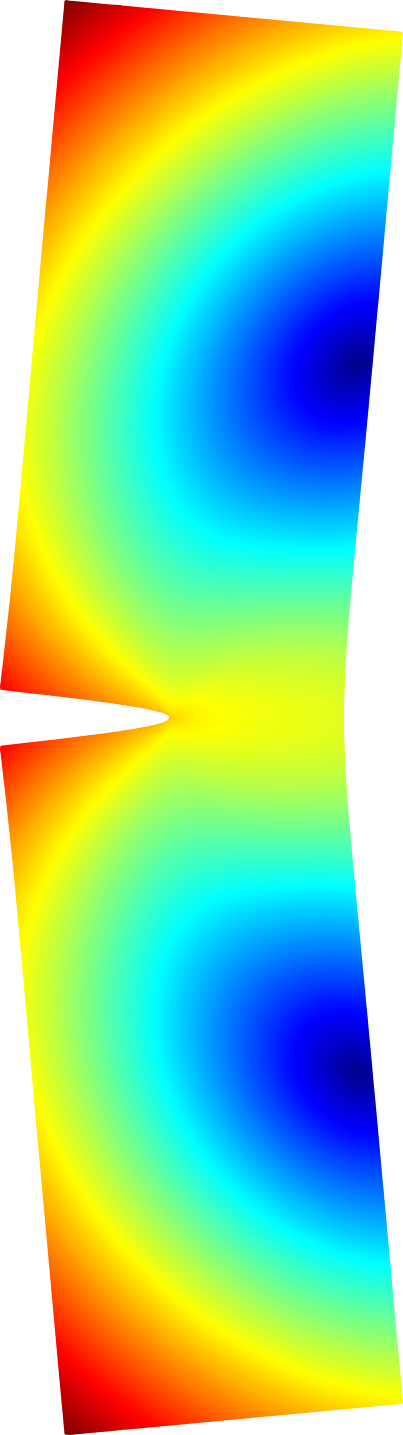} &
      \begin{tikzpicture}
        \begin{axis}[
            enlargelimits=false,
            hide axis,
            scale only axis,
            width=0pt,
            height=0pt,
            colorbar,
            point meta min=0,
            point meta max=1,
            colormap/jet,
            colorbar style={
              width=0.2cm,
              height=0.9\plotheight,
              ytick={0,1},
              scaled y ticks=false,
              yticklabels={
                \pgfmathprintnumber[sci]{2.8e-2},
                \pgfmathprintnumber{7.1}
              },
              ylabel = {\si{\milli\meter}},
              ylabel style={
                rotate=-180,
                yshift=-4.0em,
              },
            },
          ]
          \addplot[draw=none] coordinates {(0,0)};
        \end{axis}
      \end{tikzpicture}
    \end{tabular}
    \caption{Magnitude of $\bv{u}$.}
    \label{fig:notch-disp}
  \end{subfigure}
  \hfill
  \begin{subfigure}[b]{\biwidth}
    \begin{center}
      \includegraphics[height=0.95\plotheight]{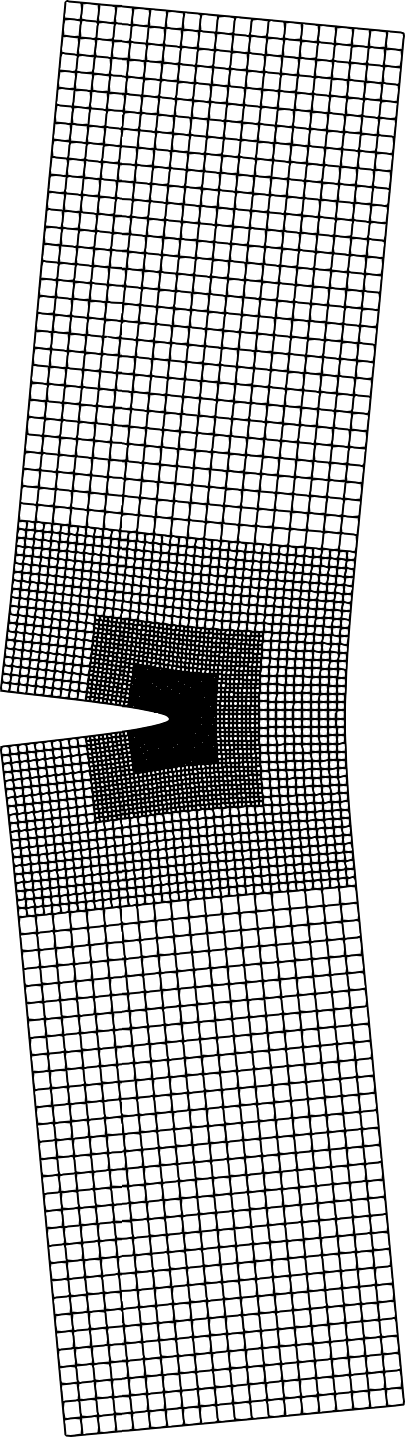}
    \end{center}
    \caption{Refined mesh.}\label{fig:notch-mesh}
  \end{subfigure}

  \def\biwidth{0.4\textwidth}
  \hfill
  \begin{subfigure}[b]{\biwidth}
    \centering
    \includegraphics[width=\textwidth]{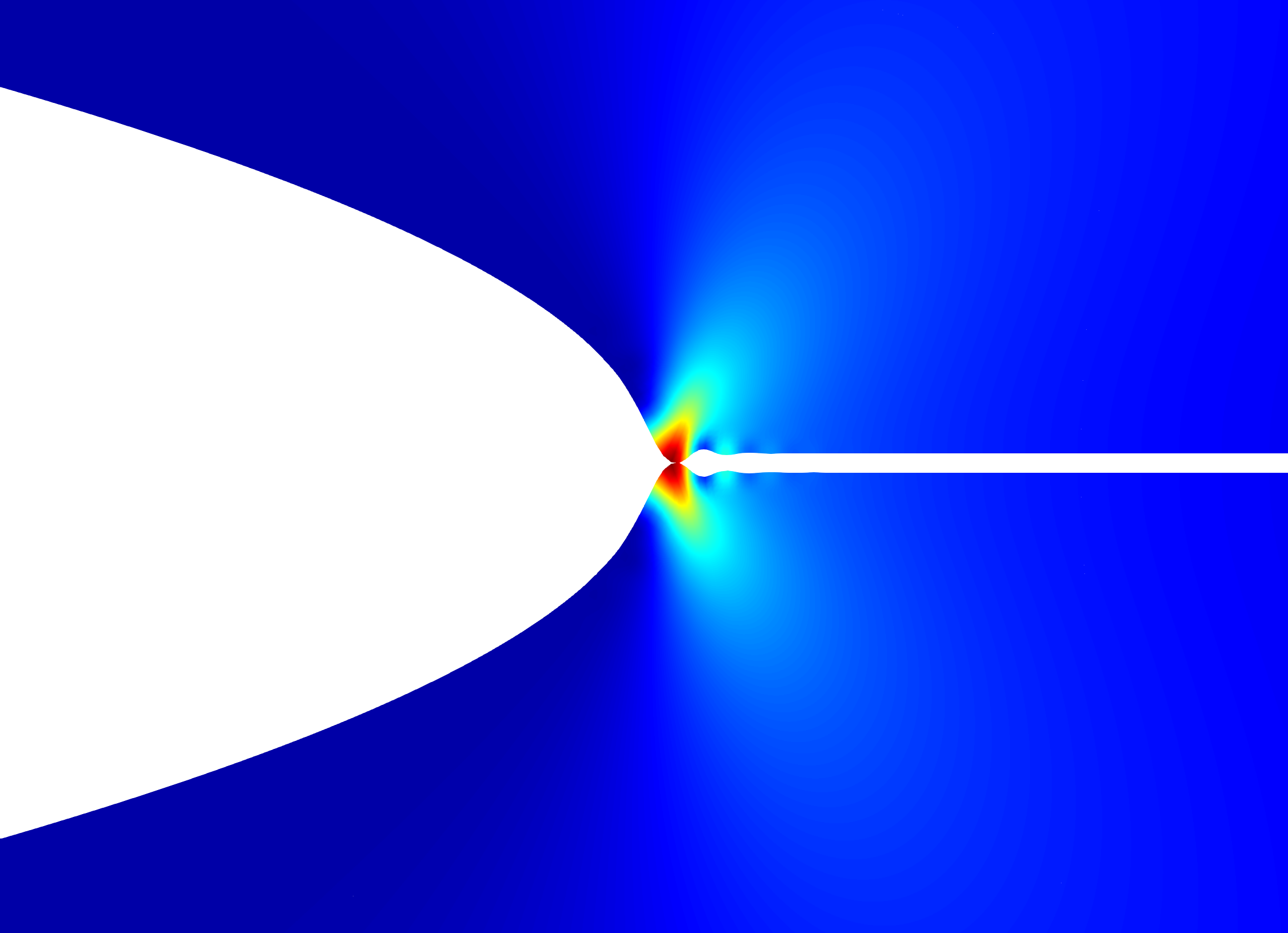}
    \caption{
      Close-up of \(\sigma_{22}\) near the crack tip, illustrating the stress
      singularity.
    }
    \label{fig:notch-stress-zoom}
  \end{subfigure}
  \hfill
  \begin{subfigure}[b]{\biwidth}
    \centering
    \includegraphics[width=\textwidth]{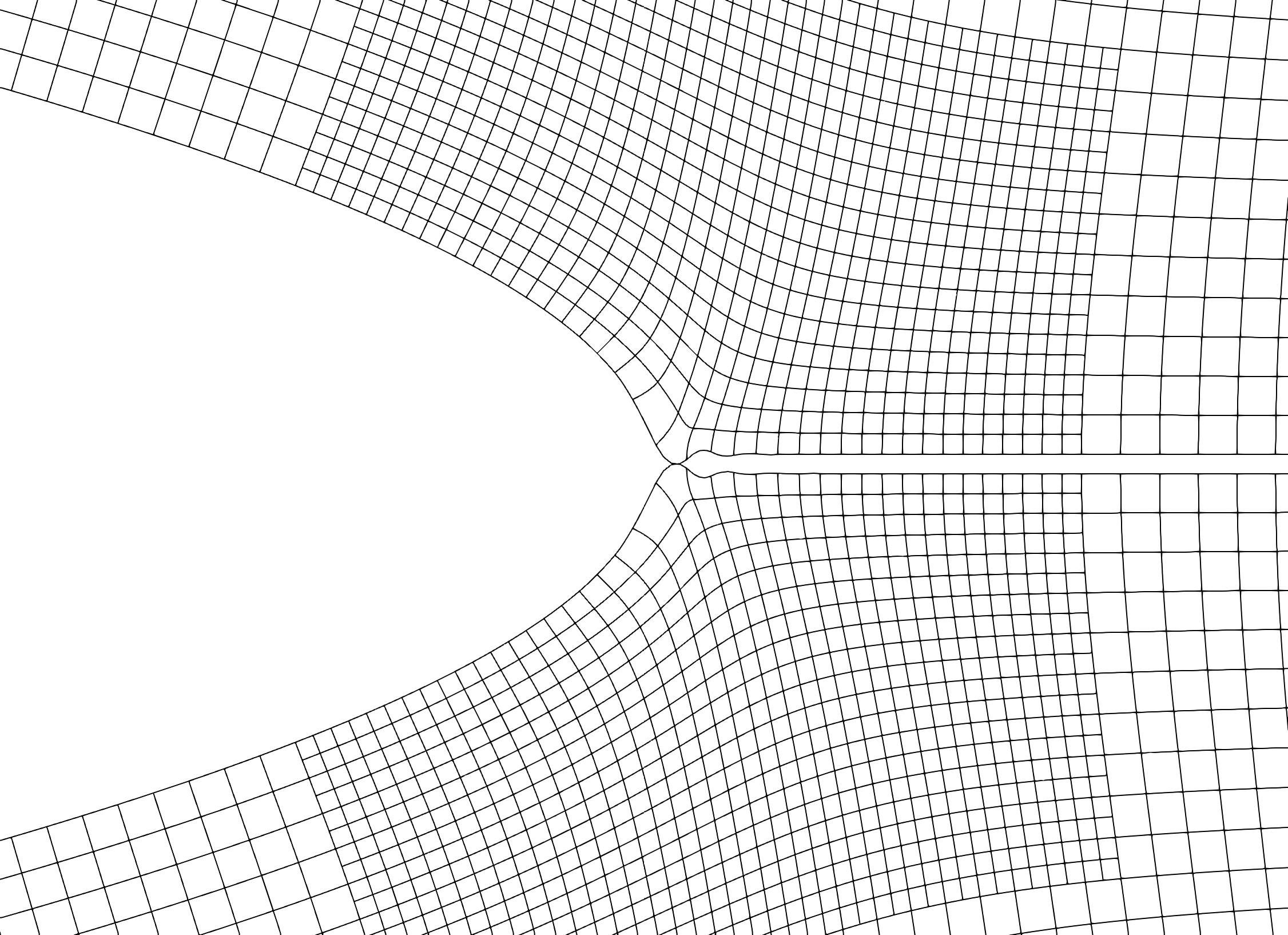}
    \caption{Close-up of the locally refined mesh in the vicinity of the crack tip.}
    \label{fig:notch-mesh-zoom}
  \end{subfigure}
  \hfill\strut

  \caption{
    Example of a locally refined mesh for a SENT benchmark, using \(\bv{p}=(4,4)\).
    \Cref{fig:notch-stress} shows the vertical stress component \(\sigma_{22}\), exhibiting
    the expected singular behavior at the crack tip.
    \Cref{fig:notch-disp} displays the magnitude of the displacement field, \(\|\bv{u}\|\).
    \Cref{fig:notch-mesh} depicts the locally refined mesh after six refinement steps.
    A close-up of the stress field near the crack tip is provided in
    \cref{fig:notch-stress-zoom}, highlighting the strong stress concentration.
    Finally, \cref{fig:notch-mesh-zoom} shows the corresponding local mesh refinement in the
    vicinity of the crack tip.
    Local refinement concentrates degrees of freedom near the singularity while
    preserving the expected cohomology.
  }
  \label{fig:notch-example}
\end{figure}

The test is performed for various polynomial degrees and values of \(\nu \in \{0.10, 0.30,
0.49\}\). The fixed parameter values are \(E=\qty{5.5}{\giga\pascal}\) and
\(\bv{T}=(0,T)^T\), where \(T = \qty{100}{\mega\pascal}\).
In each test, we start with a mesh of \(4\times8\) uniform \qbox{(\bv{p}+\bv{1})}es. At
each refinement step, we select and refine the \(4\times2\) \qbox{(\bv{p}+\bv{1})}es from
the highest level that surround the crack tip.
An example for \(\bv{p}=(4,4), \, \nu=0.30\), and six steps of refinement can be seen in
\cref{fig:notch-example}.

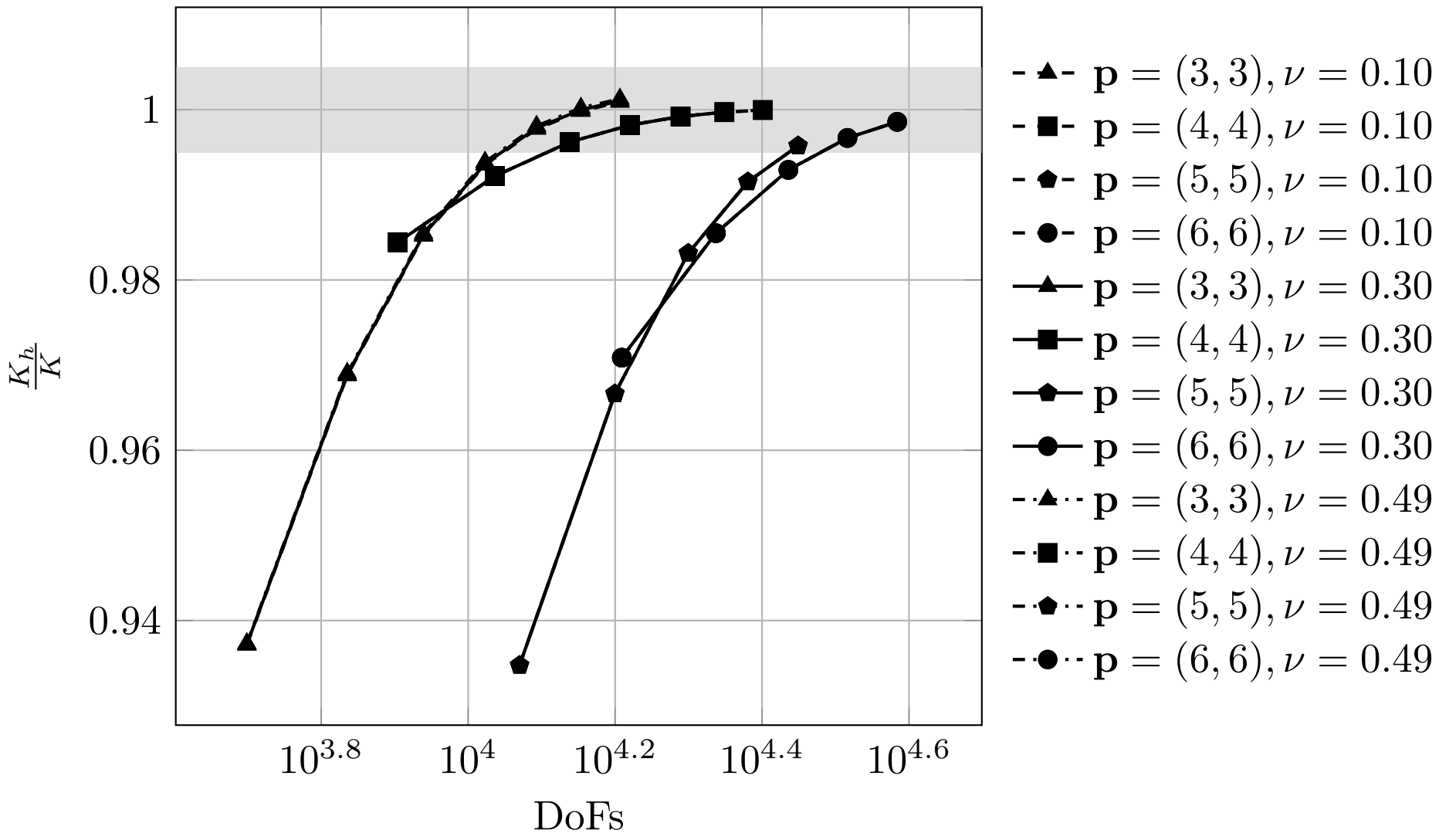
\begin{figure}[!ht]
  \centering
  \begin{tikzpicture}
    \begin{semilogxaxis}[
        width=0.7\textwidth,
        height=0.4\textheight,
        xlabel={DoFs},
        ylabel={\(\frac{K_h}{K}\)},
        grid=both,
        grid style={line width=0.2pt, draw=gray!30},
        major grid style={line width=0.4pt, draw=gray!60},
        legend pos=south east,
        legend cell align=left,
        mark size=2pt,
        legend style={
          at={(1.02,0.5)},
          anchor=west,
          draw=none,
          cells={anchor=west},
        },
        xmin=4e3,
        xmax=5e4,
      ]

      \def\K{79.21479741165818}

      \addplot[
        color=black,
        mark=triangle*,
        thick,
        dashed,
        mark options={solid},
      ] table[
        x = dofs,
        y expr=\thisrow{K}/\K,
        col sep=comma,
      ] {figures/notch-p3-v10.csv};
      \addlegendentry{\(\bv{p}=(3,3), \nu=0.10\)}

      \addplot[
        color=black,
        mark=square*,
        thick,
        dashed,
        mark options={solid},
      ] table[
        x=dofs,
        y expr=\thisrow{K}/\K,
        col sep=comma,
      ] {figures/notch-p4-v10.csv};
      \addlegendentry{\(\bv{p}=(4,4), \nu=0.10\)}

      \addplot[
        color=black,
        mark=pentagon*,
        thick,
        dashed,
        mark options={solid},
      ] table[
        x=dofs,
        y expr=\thisrow{K}/\K,
        col sep=comma,
      ] {figures/notch-p5-v10.csv};
      \addlegendentry{\(\bv{p}=(5,5), \nu=0.10\)}

      \addplot[
        color=black,
        mark=*,
        thick,
        dashed,
        mark options={solid},
      ] table[
        x=dofs,
        y expr=\thisrow{K}/\K,
        col sep=comma,
      ] {figures/notch-p6-v10.csv};
      \addlegendentry{\(\bv{p}=(6,6), \nu=0.10\)}

      \addplot[
        color=black,
        mark=triangle*,
        thick,
        solid,
      ] table[
        x = dofs,
        y expr=\thisrow{K}/\K,
        col sep=comma,
      ] {figures/notch-p3-v30.csv};
      \addlegendentry{\(\bv{p}=(3,3), \nu=0.30\)}

      \addplot[
        color=black,
        mark=square*,
        thick,
        solid,
      ] table[
        x=dofs,
        y expr=\thisrow{K}/\K,
        col sep=comma,
      ] {figures/notch-p4-v30.csv};
      \addlegendentry{\(\bv{p}=(4,4), \nu=0.30\)}

      \addplot[
        color=black,
        mark=pentagon*,
        thick,
        solid,
      ] table[
        x=dofs,
        y expr=\thisrow{K}/\K,
        col sep=comma,
      ] {figures/notch-p5-v30.csv};
      \addlegendentry{\(\bv{p}=(5,5), \nu=0.30\)}

      \addplot[
        color=black,
        mark=*,
        thick,
        solid,
      ] table[
        x=dofs,
        y expr=\thisrow{K}/\K,
        col sep=comma,
      ] {figures/notch-p6-v30.csv};
      \addlegendentry{\(\bv{p}=(6,6), \nu=0.30\)}

      \addplot[
        color=black,
        mark=triangle*,
        thick,
        dash dot,
        mark options={solid},
      ] table[
        x = dofs,
        y expr=\thisrow{K}/\K,
        col sep=comma,
      ] {figures/notch-p3-v49.csv};
      \addlegendentry{\(\bv{p}=(3,3), \nu=0.49\)}

      \addplot[
        color=black,
        mark=square*,
        thick,
        dash dot,
        mark options={solid},
      ] table[
        x=dofs,
        y expr=\thisrow{K}/\K,
        col sep=comma,
      ] {figures/notch-p4-v49.csv};
      \addlegendentry{\(\bv{p}=(4,4), \nu=0.49\)}

      \addplot[
        color=black,
        mark=pentagon*,
        thick,
        dash dot,
        mark options={solid},
      ] table[
        x=dofs,
        y expr=\thisrow{K}/\K,
        col sep=comma,
      ] {figures/notch-p5-v49.csv};
      \addlegendentry{\(\bv{p}=(5,5), \nu=0.49\)}

      \addplot[
        color=black,
        mark=*,
        thick,
        dash dot,
        mark options={solid},
      ] table[
        x=dofs,
        y expr=\thisrow{K}/\K,
        col sep=comma,
      ] {figures/notch-p6-v49.csv};
      \addlegendentry{\(\bv{p}=(6,6), \nu=0.49\)}

      \addplot[
        name path=lower,
        draw=none,
        forget plot,
        domain=4e3:5e4,
      ] {0.995};
      \addplot[
        name path=upper,
        draw=none,
        forget plot,
        domain=4e3:5e4,
      ] {1.005};
      \addplot[
        fill=gray!50,
        fill opacity=0.5,
        draw=none,
        forget plot,
      ] fill between[of=lower and upper];

    \end{semilogxaxis}
  \end{tikzpicture}
  \caption{
    Convergence of the stress intensity factor \(K_h\) for
    \eqref{eq:2d-rot-elasticity-mwf}.
    Note the stability with respect to \(\nu\), indicated by the overlapping
    lines, and the absence of
    visible locking in these tests at \(\nu = 0.49\).
    The gray band marks \(\pm0.5\%\) around the empirical reference value
    \(K\) \cite{Tada2000}.
  }
  \label{fig:notch-convergence}
\end{figure}

\Cref{fig:notch-convergence} shows the convergence results for the SENT benchmark.
This problem illustrates some of the benefits and downsides of high-regularity bases, as is
the case for B-splines.
While the arbitrary smoothness is crucial to discretize \eqref{eq:2d-rot-elasticity-mwf}, it
introduces other complexities.
In particular, for a mixed formulation such as \eqref{eq:2d-rot-elasticity-mwf}, imposing
\(u_2=0\) on \(\Gamma_{C}\) weakly introduces oscillations due to the large support of
B-splines, as can be seen in detail in \cref{fig:notch-stress-zoom}.
Nonetheless, the \qbox{(\bv{p}+\bv{1})} refinement strategy produces qualitatively correct
results.
After five levels, \(K_h\) differs from the empirical reference \(K\) by less than 0.5\% for
every tested polynomial degree and Poisson's ratio.

\section{Conclusion}

In this work, we have developed an a priori refinement strategy for HB-splines that
preserves the cohomology of hierarchical BGG discretizations. The analysis builds upon the
exactness results of \cite{Shepherd2024}, which establish the required properties of the
input complexes. Combined with the abstract BGG framework of \cite{Arnold2021}, this implies
preservation of the cohomology of the corresponding discrete output complexes. Consequently,
our results generalize those of \cite{Dijkstra2026}, where a similar approach was proposed
for the de Rham complex. The theoretical developments are supported by numerical examples
illustrating the lack of cohomology preservation for arbitrary refinements, adaptive
refinement, and mixed formulations for higher-order complexes using HB-spline spaces.
Together, these results demonstrate that hierarchical B-splines provide a practical
framework for the structure-preserving discretization of BGG complexes involving
higher-order differential operators.

The present paper leaves open some natural research directions. The work done in
\cite{C.Cabanas2026-2} allows for more general refinement than the current
approach. However, it
is limited to two-dimensional domains and the de Rham complex. With some modifications, it
is conceivable that an algorithm similar to the one used in that work can be adapted for BGG
complexes in general dimensions. Another natural extension concerns the restriction on
\(\domain\). The BGG construction for more general manifolds than what we presented is still
an active field of research. A promising direction to address complicated geometries is to
use immersed boundary methods \cite{Peskin2002}, and relate them to the FEEC framework.
These methods could provide a practical route for applying the present construction to
geometrically complex domains while retaining the tensor-product structure of spline spaces.
Finally, as mentioned in the introduction, other types of locally refined spline spaces
exist in the literature, and their adaptation to BGG complexes might be beneficial to some
applications \cite{Patrizi2020}.

\printbibliography

\end{document}